\documentclass[11pt,a4paper]{article}

\usepackage[T1]{fontenc}
\usepackage{lmodern}
\usepackage[dvipsnames]{xcolor}
\usepackage{microtype}
\usepackage{amsmath,amssymb,amsthm}
\usepackage{booktabs}
\usepackage[authoryear,round]{natbib}
\usepackage[margin=1in]{geometry}
\usepackage{graphicx}
\usepackage{makecell}
\usepackage{hyperref}

\hypersetup{
    colorlinks=true,
    linkcolor=cyan!60!black,
    citecolor=MidnightBlue,
    urlcolor=magenta,
    pdftitle={Exclusive Lasso: A network diffusion perspective}
}

\allowdisplaybreaks[1]
\newtheorem{theorem}{Theorem}[section]
\newtheorem{remark}{Remark}[section]
\newtheorem{lemma}[theorem]{Lemma}
\newtheorem{corollary}[theorem]{Corollary}
\newtheorem{proposition}[theorem]{Proposition}
\numberwithin{equation}{section}

\title{\textbf{Exclusive Lasso: A network diffusion perspective}}

\newcommand{\authoraffil}[5][0.31\linewidth]{\begin{minipage}[t]{#1}
    \centering
    \setlength{\parindent}{0pt}
    \setlength{\parskip}{0pt}
    {\normalsize\bfseries
      #2\textsuperscript{*}\par}
    \vspace{3pt}
    {\normalfont\fontsize{9.5}{11}\selectfont
      #3\par
      #4\par}
    \vspace{3pt}
    {\footnotesize
      \href{mailto:#5}{\nolinkurl{#5}}\par}
  \end{minipage}}

\newcommand{\paperAuthors}{\begin{minipage}{0.96\textwidth}
    \centering

    \authoraffil
      {Clarence~Chew}
      {Department of Mathematics}
      {National University of Singapore}
      {clarence_chew_@u.nus.edu}\hfill
    \authoraffil
      {Subhro~Ghosh}
      {Department of Mathematics}
      {National University of Singapore}
      {subhrowork@gmail.com}\hfill
    \authoraffil
      {Samriddha~Lahiry}
      {Department of Statistics and Data Science}
      {National University of Singapore}
      {slahiry@nus.edu.sg}

    \par\vspace{16pt}

    \authoraffil[0.46\linewidth]
      {Soumendu Sundar~Mukherjee}
      {Statistics and Mathematics Unit}
      {Indian Statistical Institute}
      {ssmukherjee@isical.ac.in}\hspace{0.04\linewidth}\authoraffil[0.46\linewidth]
      {Kin~Aun~Tan}
      {Department of Mathematics}
      {National University of Singapore}
      {kinaun.tan@u.nus.edu}\end{minipage}}

\author{\paperAuthors}
\date{}

\begin{document}
\maketitle

\begingroup
  \renewcommand{\thefootnote}{\fnsymbol{footnote}}
  \footnotetext[1]{Authors are listed in alphabetical order of their surnames.}
\endgroup

\begin{abstract}

The exclusive Lasso is a sparsity-inducing method that promotes coordinatewise sparsity within groups, rather than sparsity in the number of active groups. We develop a graph-diffusion formulation of the exclusive Lasso for structured predictors, in which the groups arise as the connected components of a weighted predictor graph. By diffusing coefficient magnitudes and suitably normalizing the resulting heat-kernel averages, we construct a convex penalty that interpolates between Euclidean-norm regularization and the exclusive Lasso, recovering the latter in the long-time limit. This formulation incorporates the geometry of the graph Laplacian directly into the penalty, allowing relationships among predictors within each group to influence regularization at finite diffusion times.

For general convex and differentiable loss functions, we derive estimation and prediction guarantees by combining objective approximation with a localized curvature analysis. Our analysis also extends the existing statistical theory for the ordinary exclusive Lasso by establishing high-probability bounds under independent sub-Gaussian designs, allowing for unbounded predictors. In a bounded-design setting common to both analyses, we obtain squared estimation and prediction error bounds of the order of the logarithm of the dimension divided by the sample size, improving upon the square-root dependence on this ratio in earlier exclusive-Lasso bounds. To give concrete examples, we specialize our general results to linear regression with Gaussian noise and to logistic regression. We further consider several notions of recovery, including signed-support recovery, active-group identification, and within-group representative selection, and establish sufficient conditions under which each can be achieved through thresholding and ranking. These results quantify the statistical effects of finite diffusion and provide a unified framework for analyzing exclusive regularization across a broad class of loss functions.
\end{abstract}

\setcounter{tocdepth}{2}
\tableofcontents

\clearpage

\section{Introduction}
\label{sec:introduction}

In regression with grouped predictors, a parsimonious model need not
be one that uses the fewest groups. Several groups may carry
complementary information, while variables within a group provide
partly redundant representations. The objective is then to retain
an informative combination of predictors while limiting the number
of redundant variables selected from each group. Addressing this
objective requires distinguishing two aspects of selection: which
groups contribute to the model, and which variables are retained
within each group.

Quantitative spectroscopy provides a concrete example. Each specimen
is measured at many wavelengths, and the resulting spectral
intensities are used to predict a chemical concentration measured
separately in the laboratory. Wavelength selection aims to preserve
information relevant to the target while limiting collinearity
among the retained measurements. For the prediction of chlorophyll
and carotenoid content in cucumber leaves, \citet{Zou2010} first
selected informative wavelength intervals and then applied the
successive projections algorithm to reduce collinearity before
fitting a multiple linear regression model. This algorithm was
developed specifically for selecting less collinear variables in
spectroscopic calibration \citep{Araujo2001}. Thus, identifying useful
spectral regions and limiting collinearity among the selected
wavelengths are distinct, practically motivated parts of the
modelling problem.

Classical regularizers express different preferences about grouped
predictors. The Lasso promotes sparsity among individual
coefficients without explicitly incorporating group membership
\citep{Tibshirani1996}. The group Lasso instead encourages the
selection or elimination of groups \citep{YuanLin2006}.
Exclusive regularization addresses a complementary objective:
it promotes competition among variables within a group.
Introduced by \citet{Zhou2010} for multi-task feature selection,
the exclusive Lasso was developed for within-group selection
in regression by \citet{CampbellAllen2017}, with an application
to nuclear magnetic resonance spectroscopy. It encourages sparse
representations within groups without prescribing a fixed number
of selected variables.
Subsequent work has extended exclusive regularization to
overlapping groups \citep{Kong2014}. \citet{Gregoratti2021}
developed optimization methods and established conditions for identifying the nonzero coordinates and recovering their signs.
Computational advances also include methods for solving
large-scale exclusive-Lasso problems \citep{Lin2024}.
Our focus is on an additional aspect of this structure:
incorporating relationships among predictors within a group,
and quantifying their role in estimation and prediction
guarantees.

The ordinary exclusive penalty treats the members of a group
symmetrically. Although the empirical loss can distinguish their
predictive contributions, the penalty itself does not distinguish
different relationships among them. Within a spectral interval,
for example, some pairs of wavelengths may provide nearly
identical measurements, whereas others may retain more distinct
information. A weighted predictor graph offers a way to encode
these differences: vertices represent variables and edge weights
encode specified similarities between them. We consider a fixed
graph whose connected components define the groups. The graph
therefore records both group membership and relationships within
each group.

We adopt a flexible framework to embed this graph structure using heat flow,  which provides a systematic way to average values over the
graph. It averages values along graph edges, so short diffusion
times predominantly reflect local connections, whereas the
values approach their average within each connected component
as diffusion time tends to infinity. In the context of group
selection, \citet{GhoshMukherjee2025} used this principle to
construct a penalty connecting the Lasso to a weighted group
Lasso. We develop the complementary construction for within-group
competition, using diffusion to obtain a family of penalties
with an exclusive-Lasso limit.

Specifically, we diffuse coefficient magnitudes and normalize
their aggregation to correct for averaging within each connected
component. The resulting penalty is convex and connects
Euclidean-norm regularization at zero diffusion time to the
exclusive norm as diffusion time tends to infinity. At finite
diffusion times, graph connectivity affects both the weighting
of individual coefficients and the interactions between them.
The penalty can therefore distinguish coefficient vectors that
ordinary exclusive regularization treats alike. Diffusion time
controls how extensively coefficient magnitudes are averaged
within each group, separately from the overall strength of
penalization.

For the ordinary exclusive-norm estimator, our analysis extends
the design scope of the squared-loss bounds in
\citet{CampbellAllen2017}. Their analysis uses bounded,
identically distributed predictors. We allow independent design
rows with a common positive-definite second-moment matrix and
a uniform directional sub-Gaussian bound, including unbounded
predictors. Under these
conditions, we obtain explicit probability bounds for
estimation and prediction. Our analysis also accommodates general convex differentiable
losses and yields explicit estimation and prediction guarantees
for logistic regression.

In a shared bounded-design setting, our analysis yields sharper
error bounds than those of \citet{CampbellAllen2017}. For a Rademacher design with two equally sized groups
and one nonzero coefficient of the same fixed magnitude in each
group, the squared estimation and prediction bounds have order
$\log p/n$ when the noise variance is fixed. The earlier
displayed bounds involve the square root of this ratio;
Section~\ref{sec:exclusive-rate-comparison} gives the precise
comparison. The statistical argument builds on general
norm-regularization theory \citep{Banerjee2014}, while the
finite-time analysis additionally quantifies the error
introduced by graph diffusion.

\subsection{Main contributions}
\label{sec:contributions}

\begin{enumerate}

\item \emph{A graph-dependent family of exclusive penalties.}
We construct a family of convex penalties by diffusing coefficient
magnitudes over a fixed weighted predictor graph and normalizing
the resulting averages. The penalty equals the Euclidean norm at
zero diffusion time and converges to the exclusive norm associated
with the graph's connected components. At finite times, the graph
determines both the weighting of individual coefficients and the
interactions between coefficients within each group. The construction
therefore incorporates relationships that are not specified by group
membership alone, with diffusion time controlling their contribution
to regularization
(Section~\ref{sec:penalty}).

\item \emph{Quantitative approximation and a general estimation theorem.}
We bound the difference between the finite-time and limiting
penalized objectives, with exponential decay in diffusion time
and explicit dependence on the graph's mixing rate, component
sizes, and coefficient magnitudes. This comparison shows that
a minimizer of the diffusion objective approximately minimizes
the exclusive-Lasso objective. We use this relation to derive
estimation and prediction bounds for
convex differentiable losses under regularity conditions of the loss function.
The same argument at zero approximation allowance gives corresponding
guarantees for the limiting exclusive estimator
(Theorem~\ref{gc:thm:general-bounds} and
Corollary~\ref{gc:cor:pure}).

\item \emph{Design extensions and explicit statistical rates.}
For the limiting exclusive-norm estimator, we obtain
high-probability estimation and prediction bounds under
independent sub-Gaussian designs, allowing unbounded predictors.
A common bounded-design specialization with fixed support size
gives faster squared-error bounds than the earlier
exclusive-Lasso analysis
(Section~\ref{sec:exclusive-rate-comparison}).

\item \emph{Recovery of support, active groups, and representatives.}
The coefficient bounds can be translated into conditions
for exact identification of the nonzero coordinates and recovery
of their signs,
identification of active groups, and selection of representatives
within active groups by thresholding and ranking the estimates.
We give
finite-sample recovery
probabilities and sufficient conditions for consistency
(Theorem~\ref{rec:thm:support} and
Corollary~\ref{rec:cor:groups}).

\end{enumerate}

\subsection{Outline of the paper}
Section~\ref{sec:setup} introduces the predictor graph, the exclusive norm and its dual, and heat flow while
Section~\ref{sec:penalty} constructs the diffusion penalty. Section~\ref{sec:theory} develops the
estimation, prediction, and recovery guarantees, and Section~\ref{sec:examples} specializes them to
squared and logistic losses. Section~\ref{sec:discussion} concludes
with limitations and open questions. Proofs and supporting results are collected in Appendices~\ref
{sec:proofs} and~\ref{app:examples}.
\section{Predictor graph, exclusive Lasso, and heat flow}\label{sec:setup}\label{sec:exclusive}
Let $G=(V,E)$ be a fixed undirected graph on $V=[p]=\{1,\ldots,p\}$ with nonnegative edge weights. 
Each vertex represents one predictor. 
Let \(A\) be the weighted adjacency matrix and \(D\) the diagonal degree matrix. Write \(L=D-A\) for the graph Laplacian.
We note that the matrix $L$ is symmetric and positive semidefinite. Let $C_1,\ldots,C_d$ be the connected components obtained using the edges of strictly positive weight. 
The null space of $L$ consists of vectors constant on each connected component.
When $L\ne0$, let $\lambda_g$ be its smallest positive eigenvalue.
For $i\in C_j$, put
\[ \mathbf C_i:=|C_j|,\qquad C_{\max}:=\max_{1\leq j\leq d}|C_j|. \]

The components $C_i$ specify the predictor groups, and thus specify the partition used in the exclusive norm, which will be used for regularization. Exclusive regularization is designed for settings in which these predictor groups may contribute to the response, but predictors within a group compete to represent that contribution.
The original multi-task formulation of \citet{Zhou2010} and the regression analysis of \citet{CampbellAllen2017} illustrate this distinction from whole-group selection.
 We first define this norm and its dual, then describe the heat flow on $G$ that will yield a finite-time approximation. 

\subsection{The exclusive norm and its dual}
Consider the component partition $C_1,\ldots,C_d$ introduced above. 
For $\beta\in\mathbb R^p$, let $\beta_{C_j}$ denote its restriction to $C_j$ and define the exclusive norm as follows:
\[
P(\beta)=\left(\sum_{j=1}^d\|\beta_{C_j}\|_1^2\right)^{1/2}.
\]
The inner $\ell_1$ norms encourage sparsity within groups, while the outer $\ell_2$ norm aggregates their magnitudes without the groupwise $\ell_1$ penalty of the group Lasso.
In particular,
\[
P(\beta)^2=\|\beta\|_2^2+
2\sum_{j=1}^d\sum_{\substack{k<\ell\\k,\ell\in C_j}}|\beta_k\beta_\ell|.
\]
The cross-products penalize simultaneous nonzero coefficients within the same group.
This encourages competition within groups, but does not ensure exactly one selected predictor per group.
We note that, with a single group, $P=\|\cdot\|_1$; with singleton groups, $P=\|\cdot\|_2$.
It can be easily verified that $P$ is a norm and it will be used as the penalty for the exclusive Lasso.

The elementary inequalities between the $\ell_1$ and $\ell_2$ norms give
\begin{equation}\label{ex:eq:norm-comparison}
\|\beta\|_2\leq P(\beta)\leq\sqrt{C_{\max}}\|\beta\|_2.
\end{equation}

The norm formulation is particularly useful for error analysis because it provides a homogeneous penalty and an explicit dual norm.
An atomic-norm treatment of exclusive group sparsity is developed by \citet{Gregoratti2021}.
Here we need only the duality inequality and the elementary norm comparisons established above.
These properties will allow us to control the stochastic linear term in the loss without imposing a decomposition of the penalty across an active support and its complement.

The dual norm has the explicit form
\begin{equation}\label{ex:eq:dual}
P^*(z):=\sup_{P(\beta)\leq1}\langle z,\beta\rangle
=\left(\sum_{j=1}^d\|z_{C_j}\|_\infty^2\right)^{1/2}.
\end{equation}
Indeed, groupwise duality and Cauchy--Schwarz yield
\[
|\langle z,\beta\rangle|
\leq\sum_{j=1}^d\|z_{C_j}\|_\infty\|\beta_{C_j}\|_1
\leq\left(\sum_{j=1}^d\|z_{C_j}\|_\infty^2\right)^{1/2}P(\beta).
\]
For $z\ne0$, equality is attained by selecting a coordinate $k_j\in C_j$ with $|z_{k_j}|=\|z_{C_j}\|_\infty$ in each group and setting
\[
\beta_{k_j}=
\frac{\operatorname{sgn}(z_{k_j})\|z_{C_j}\|_\infty}
{\left(\sum_{\ell=1}^d\|z_{C_\ell}\|_\infty^2\right)^{1/2}},
\qquad \beta_k=0\quad(k\notin\{k_1,\ldots,k_d\}).
\]
This vector satisfies $P(\beta)=1$ and proves \eqref{ex:eq:dual}; the case $z=0$ is immediate.

We next describe heat flow on the predictor graph, which supplies the component averages used to approximate this penalty.

\subsection{Heat flow on the graph}
The graph supplies information beyond the component partition: two predictors in the same group may be joined directly or connected only by a long path. Such differences affect the finite-time penalty but not its limit. For background on graph heat kernels, see \citet{Chung1997}.

For $t\geq0$, set $H_t:=e^{-tL}$. 
For any initial vector $v\in\mathbb R^p$, $H_tv$ solves the heat equation on $G$:
\[\frac{d}{dt}(H_tv)=-L H_tv,\qquad H_0v=v.\]
Let $e_{C_j}$ denote the indicator vector of $C_j$. The spectral decomposition gives
\[ \lim_{t\to\infty}H_tv =\sum_{j=1}^d\frac{e_{C_j}^\top v}{|C_j|}e_{C_j}. \]
Thus heat flow averages within each connected component while preserving the separation between components.
For $\beta\in\mathbb R^p$, write $|\beta|=(|\beta_1|,\ldots,|\beta_p|)^\top$. 
In particular, for $i\in C_j$,
\[ (H_t|\beta|)_i\longrightarrow\frac{\|\beta_{C_j}\|_1}{|C_j|}, \qquad (H_t)_{ii}\longrightarrow\frac1{|C_j|}.\]

\subsection{Data and notation}
Let $X\in\mathbb R^{n\times p}$ be the design matrix, with $i$-th row $X_i^\top$ and $k$-th column $X_{\cdot k}$. 
The graph vertices index columns of $X$, whereas $i$ in $X_i$ indexes observations. 
Write $y=(y_1,\ldots,y_n)^\top$ for the response vector and $\beta^*\in\mathbb R^p$ for the target parameter. 
For $C\subseteq[p]$, $\beta_C$ is the corresponding subvector and $X_C$ the corresponding columns of $X$. 

The principal notation is collected in Table~\ref{tab:notation}.
\begin{table}[htbp]
\centering
\caption{Notation used throughout the paper.}\label{tab:notation}
\small
\begingroup
\renewcommand{\arraystretch}{1.12}
\begin{tabular}{@{}p{0.27\textwidth}p{0.68\textwidth}@{}}
\toprule
\textbf{Symbol} & \textbf{Meaning}\\
\midrule
$G=(V,E)$ & Predictor graph, with vertex set $V=[p]$ and edge set $E$.\\
$p$ & Number of predictors, $|V|$.\\
$n$ & Number of observations. \\
$d$ & Number of groups.\\
$L$ & Graph Laplacian, $L=D-A$.\\
$C_1,\ldots,C_d$ & The connected components of $G$.\\
$\mathbf C_i$ & Size of the component containing vertex $i$. \\
$C_{\max}$ & Largest component size, $\max_j|C_j|$.\\
$\lambda_g$ & Smallest positive eigenvalue of $L$, when $L\ne0$.\\
$t,\ H_t$ & Heat-flow time and matrix $H_t=e^{-tL}$.\\
$X\in\mathbb{R}^{n\times p}$ & Design matrix.\\
$y$ & Response vector. \\
$\beta^*$ & Target parameter.\\
$P,\ P_t$ & Exclusive-Lasso norm and finite-time heat-flow penalty.\\
$\mathcal{E}(\beta),\mathcal{E}$ & Approximation bound at $\beta$ and total error allowance.\\
$\lambda$ & Regularization parameter.\\
$\mathcal{L}_n$ & Empirical loss.\\
$\hat\beta_{t,\lambda},\ \hat\beta_{\infty,\lambda}$ & Minimizers of the finite-time and limiting penalized objectives.\\
$\Sigma$ & Common row second-moment matrix, $\mathbb E[X_iX_i^\top]$.\\
\bottomrule
\end{tabular}
\endgroup
\end{table}

\section{Exclusive Lasso via diffusion on the predictor graph}\label{sec:penalty}
The component averages produced by heat flow determine the groupwise
$\ell_1$ norms. To recover the exclusive-Lasso penalty from these averages,
we first recover the component sizes from the diagonal of $H_t$.

Define $\hat{\mathbf C}\in\mathbb R^p$ by
\[
\hat{\mathbf C}_i:=\frac1{(H_t)_{ii}}.
\]
The diagonal entries of $H_t$ are strictly positive.
Lemma~\ref{group_size_Est} proves that $(H_t)_{ii}$ lies between $1/\mathbf C_i$ and one. Thus the weight is defined for all $t\geq0$, starts at one, and tends to the size of the component containing vertex $i$.

\subsection{The diffusion penalty}
Let $\Phi(v)$ denote the vector of squared coordinates, so that
$\Phi(v)_i=v_i^2$. The heat-flow limits in Section~\ref{sec:setup} (also see
Lemma~\ref{group_size_Est}) give
\begin{align*}
\hat{\mathbf C}^{\top}\Phi(H_t|\beta|)
&\longrightarrow\sum_{j=1}^d\sum_{i\in C_j}|C_j|
\left(\frac{\|\beta_{C_j}\|_1}{|C_j|}\right)^2\\
&=\sum_{j=1}^d\|\beta_{C_j}\|_1^2=P(\beta)^2.
\end{align*}
This suggests the finite-time penalty
\begin{equation}\label{eq:heat-penalty}
P_t(\beta):=\left\{\hat{\mathbf C}^{\top}\Phi(H_t|\beta|)\right\}^{1/2}.
\end{equation}
At $t=0$, $H_0=I_p$ and $\hat{\mathbf C}_i=1$, hence
$P_0(\beta)=\|\beta\|_2$. As $t\to\infty$, $P_t(\beta)\to P(\beta)$.
Thus the heat-flow time connects an $\ell_2$ penalty to the
exclusive-Lasso norm determined by the connected components of $G$.

To see how connectivity affects competition before complete mixing, write
\[
P_t(\beta)^2=\sum_{k,\ell}|\beta_k\beta_\ell|
\sum_i\frac{(H_t)_{ik}(H_t)_{i\ell}}{(H_t)_{ii}} .
\]
The coefficient multiplying $|\beta_k\beta_\ell|$ is zero across components. Within a component it measures the overlap of the heat kernel started at $k$ and at $\ell$, with the same diagonal normalization as the penalty. Initially the coefficient is $\mathbf1_{\{k=\ell\}}$; in the limit it is one for every pair in the component. This distinguishes our construction from the diffusion of squared coefficients for group selection in \citet{GhoshMukherjee2025}.

The function $P_t$ is a norm for every $t\geq0$; a proof is given
in Appendix~\ref{app:penalty-properties}.

\subsection{Learning with a general convex loss}
Let $\mathcal L_n:\mathbb R^p\to\mathbb R$ be a convex differentiable empirical loss,
\[ \mathcal{L}_n(\beta) = \frac1n\sum_{i=1}^n\ell_i(y_i,X_i;\beta). \]
For fixed $t\geq0$ and $\lambda>0$, define the penalized objectives by
\begin{align*}
\mathcal F_{t,\lambda}(\beta)&:=\mathcal L_n(\beta)+\frac\lambda2P_t(\beta),\\
\mathcal F_{\infty,\lambda}(\beta)&:=\mathcal L_n(\beta)+\frac\lambda2P(\beta).
\end{align*}
Assuming the minima exist, let
\begin{equation}
\hat\beta_{t,\lambda}\in\arg\min_\beta\mathcal F_{t,\lambda}(\beta),
\qquad
\hat\beta_{\infty,\lambda}\in\arg\min_\beta\mathcal F_{\infty,\lambda}(\beta).\label{def_minimizers}
\end{equation}

In the next section, we discuss estimation guarantees based on these estimators.
\section{Theoretical guarantees}\label{sec:theory}
We compare the finite-time and limiting objectives and combine this
comparison with local curvature of the empirical loss. Proofs are
collected in Appendix~\ref{sec:proofs}.

\subsection{Error geometry of exclusive Lasso under heat flow dynamics}
We first introduce the approximation quantities used in the main
theorems. Their bounds are established in Section~\ref{sec:heat}.

Let
\[a_t:=\frac{\lambda e^{-t\lambda_g}C_{\max}}{4} \sqrt{C_{\max}^2(1+16e^{-2t\lambda_g})+16+32C_{\max}e^{-t\lambda_g}}, \]
\[ \mathcal{E}(\beta):=a_t\|\beta\|_2. \]
If $L=0$, set $a_t=0$ and $\mathcal{E}(\beta)=0$. Throughout the remaining sections, write
\begin{equation}\label{gc:eq:heat-error}
\mathcal{E}:=\mathcal{E}(\hat\beta_{t,\lambda})+\mathcal{E}(\hat\beta_{\infty,\lambda})=a_t\bigl(\|\hat\beta_{t,\lambda}\|_2+ \|\hat\beta_{\infty,\lambda}\|_2\bigr).
\end{equation}
The quantity $\mathcal E$ appears as an approximation error when the exclusive Lasso minimizer is replaced by the heat-flow minimizer in the objective. Concretely, Lemma~\ref{gc:lem:objective-transfer} gives
\[
\mathcal F_{\infty,\lambda}(\hat\beta_{t,\lambda})
\leq\mathcal F_{\infty,\lambda}(\hat\beta_{\infty,\lambda})
+\mathcal E.
\]

For fixed $G$ and $\lambda$, $a_t=O(e^{-t\lambda_g})$ when $L\ne0$.
Consequently, $\mathcal E=O(e^{-t\lambda_g})$ whenever the norms of the
chosen minimizers remain uniformly bounded as $t$ increases. Next, for a fixed target $\beta^*$, put
$\hat\Delta:=\hat\beta_{t,\lambda}-\beta^*$.
We measure prediction error by the empirical Bregman divergence
\citep{Bregman1967},
\[
\mathcal D_n(\beta^*+\Delta,\beta^*)
:=\mathcal L_n(\beta^*+\Delta)-\mathcal L_n(\beta^*)
-\langle\nabla\mathcal L_n(\beta^*),\Delta\rangle.
\]

First we define the following score event, in which the gradient at the target parameter is controlled. 
\[
\Omega_\lambda
:=\{P^*(\nabla\mathcal L_n(\beta^*))\leq\lambda/4\}.
\]
The results below hold on $\Omega_\lambda$; sufficient choices of
$\lambda$ for squared and logistic losses are given in
Section~\ref{sec:examples}. For $\lambda>0$ and any allowance
$\mathcal E\geq0$, define the restricted error set and its radius bound by
\[
\mathcal K_{2\mathcal{E}/\lambda}(\beta^*)
:=\left\{\Delta\in\mathbb R^p:
P(\beta^*+\Delta)\leq P(\beta^*)+\frac12P(\Delta)+\frac{2\mathcal{E}}{\lambda}\right\},
\]
\[
R_{\mathcal{E}}:=4(P(\beta^*)+\mathcal{E}/\lambda).
\]

Lemmas~\ref{gc:lem:basic-general} and~\ref{gc:lem:radius-general}
yield, on $\Omega_\lambda$,
\[
\hat\Delta\in\mathcal K_{2\mathcal E/\lambda}(\beta^*),\qquad
\mathcal D_n(\beta^*+\hat\Delta,\beta^*)
\leq\frac{3\lambda}{4}P(\hat\Delta)+\mathcal E,
\]
and
\begin{equation}\label{rad_bound}
P(\Delta)\leq R_{\mathcal E}
\text{ for }\Delta\in\mathcal K_{2\mathcal E/\lambda}(\beta^*).
\end{equation}

The exclusive norm generally does not decompose additively
across the support of $\beta^*$ and its complement, as required
by standard decomposability arguments \citep{Negahban2012}.
The radius bound above controls the restricted error set
without requiring such an additive decomposition.

\subsection{Random designs and localized restricted strong convexity}
We next establish restricted strong convexity (RSC) for the empirical
quadratic form outside a neighborhood of zero. This design bound will
be combined with a lower bound for the Bregman divergence.
Assume the rows of the design matrix $X$ satisfy
\[ X_i=\Sigma^{1/2}Y_i,\qquad \mathbb E Y_iY_i^\top=I_p,\qquad \|Y_i\|_{\psi_2}\leq K, \]
and the $Y_i$ are independent isotropic sub-Gaussian vectors. Here $\|Y_i\|_{\psi_2}=\sup_{v\in S^{p-1}}\|\langle Y_i,v\rangle\|_{\psi_2}$,
where $\|Z\|_{\psi_2}:=\inf\{a>0:\mathbb E\exp(Z^2/a^2)\leq2\}$.
The rows need not have identical distributions; the second-moment and
sub-Gaussian bounds are uniform in $i$.
We assume $\Sigma$ is fixed, symmetric and positive definite, and define
\[ \|\Delta\|_\Sigma=(\Delta^\top\Sigma\Delta)^{1/2}, \qquad \mu_\Sigma:=\mathbb E P^*(\Sigma^{1/2}g),\quad g\sim N(0,I_p). \]

When $p>n$, the matrix $X$ has a nontrivial null space, so a
positive lower bound for $\|X\Delta\|_2^2/n$ in terms of
$\|\Delta\|_\Sigma^2$ cannot hold for every $\Delta\in\mathbb R^p$.
The next theorem restricts attention to
$\Delta\in\mathcal K_{2\mathcal E/\lambda}(\beta^*)$ with
$\|\Delta\|_\Sigma\geq r_{\Sigma,\mathcal E}$, where the lower
radius is defined in the theorem.

\begin{theorem}[Localized RSC in the $\Sigma$-norm]
\label{gc:thm:rsc-general}
Under the design assumptions above, there exist constants $c,C_0,c_0>0$, depending only on $K$, such
that the following holds. For $\lambda>0$ and $\mathcal E\geq0$, define
\[ r_{\Sigma,\mathcal{E}} :=C_0\frac{(P(\beta^*)+\mathcal{E}/\lambda)\mu_\Sigma}{\sqrt n}. \]
For $0<u\leq c_0\sqrt n$, with probability at least $1-2e^{-u^2}$,
\[ \frac1n\|X\Delta\|_2^2 \geq c\|\Delta\|_\Sigma^2 \]
simultaneously for every $\lambda>0$, every $\mathcal{E}\geq0$ and every $\Delta\in\mathcal K_{2\mathcal{E}/\lambda}(\beta^*)$ satisfying $\|\Delta\|_\Sigma\geq r_{\Sigma,\mathcal{E}}$.
In particular, this holds for the error $\mathcal{E}$ in \eqref{gc:eq:heat-error}.
\end{theorem}

\subsection{Estimation and Bregman prediction bounds}\label{sec:bounds}
Next we state one deterministic theorem which handles both squared loss and logistic loss.
Its lower radius $r$ accounts for the complexity of the restricted error
set. Its upper radius $r_0$ describes the region on which the loss admits a quadratic lower bound. Squared loss permits $r_0=\infty$; logistic loss
will use a finite $r_0$ and an explicit localization condition.

Write
$\mathcal K=\mathcal K_{2\mathcal E/\lambda}(\beta^*)$, where
$\mathcal E$ is as defined in \eqref{gc:eq:heat-error}. Further define
\[
\Psi_\Sigma(\mathcal K):=
\sup_{\Delta\in\mathcal K\setminus\{0\}}
\frac{P(\Delta)}{\|\Delta\|_\Sigma},\qquad
A:=\frac{3\lambda}{4}\Psi_\Sigma(\mathcal K),
\]
with $\Psi_\Sigma(\{0\})=0$, and put
\[
q_{\mathcal E}:=\frac{A+\sqrt{A^2+4\kappa\mathcal E}}{2\kappa},
\qquad B_{\mathcal E}:=\max\{r,q_{\mathcal E}\}.
\]

\begin{theorem}[Estimation and prediction under a local quadratic lower bound]
\label{gc:thm:general-bounds}
Assume that $\mathcal L_n$ is convex and differentiable, $\lambda>0$,
and $\Omega_\lambda$ holds. 
Let $0\leq r<r_0\leq\infty$ and $\kappa>0$. Suppose that
\begin{equation}\label{gc:eq:unified-curvature}
D_n(\Delta):=\mathcal D_n(\beta^*+\Delta,\beta^*)
\geq\kappa\|\Delta\|_\Sigma^2
\quad\text{for all }\Delta\in\mathcal K
\text{ with }r\leq\|\Delta\|_\Sigma\leq r_0.
\end{equation}
If $r_0<\infty$, assume in addition that
\begin{equation}\label{gc:eq:localization-condition}
Ar_0+\mathcal E<\kappa r_0^2.
\end{equation}
Then
\begin{enumerate}
\item \begin{equation}\label{gc:eq:unified-bounds}
\|\hat\beta_{t,\lambda}-\beta^*\|_\Sigma\leq B_{\mathcal E},
\qquad
\mathcal D_n(\hat\beta_{t,\lambda},\beta^*)
\leq A B_{\mathcal E}+\mathcal E.
\end{equation}
In the finite-radius case, also
$\|\hat\beta_{t,\lambda}-\beta^*\|_\Sigma<r_0$.
\item
If $\lambda_{\min}(\Sigma)\geq\rho_{\min}>0$, then
\[
\|\hat\beta_{t,\lambda}-\beta^*\|_2
\leq\rho_{\min}^{-1/2} B_{\mathcal E}.
\]
\item
The following less sharp, additive bounds hold:
\begin{align}
B_{\mathcal E}&\leq r+\frac A\kappa+
\sqrt{\frac{\mathcal E}{\kappa}},\label{gc:eq:additive-estimation}\\
\mathcal D_n(\hat\beta_{t,\lambda},\beta^*)
&\leq Ar+\frac{3A^2}{2\kappa}+\frac32\mathcal E.
\label{gc:eq:additive-bregman}
\end{align}
\end{enumerate}
All assertions are deterministic on the stated events; in particular,
$\mathcal E$ may depend on the observations.
\end{theorem}

\begin{corollary}[Exclusive Lasso without diffusion]
\label{gc:cor:pure}
Assume that $\mathcal L_n$ is convex and differentiable,
$\lambda>0$, and $\Sigma$ is symmetric positive definite.
Let $\hat\beta_{\infty,\lambda}$ minimize the objective in
\eqref{def_minimizers}, and assume $\Omega_\lambda$.
On $\mathcal K_0(\beta^*)$, assume the lower bound
\eqref{gc:eq:unified-curvature} for
$r\leq\|\Delta\|_\Sigma\leq r_0$, where
$0\leq r<r_0\leq\infty$ and $\kappa>0$.
Put
\[
A_0:=\frac{3\lambda}{4}\Psi_\Sigma(\mathcal K_0(\beta^*)),
\]
with the same zero-set convention as in
Theorem~\ref{gc:thm:general-bounds}.
If $r_0<\infty$, suppose $A_0<\kappa r_0$. Then
\[
\|\hat\beta_{\infty,\lambda}-\beta^*\|_\Sigma
\leq\max\{r,A_0/\kappa\},
\]
and
\[
\mathcal D_n(\hat\beta_{\infty,\lambda},\beta^*)
\leq A_0\max\{r,A_0/\kappa\}.
\]
\end{corollary}

\subsection{Support and representative recovery}
\label{rec:sec:main}

We use the coefficient bounds to recover the coordinate support,
the active groups, and either a dominant or an acceptable
representative within each active group.  The formulation
applies to the general loss; its squared-loss and logistic-loss
specializations appear in Sections~\ref{sec:squared}
and~\ref{sec:logistic}.

For $\tau\geq0$, define the selection rules as follows:
\begin{equation}
\label{rec:eq:selectors}
\begin{aligned}
 \widetilde\beta_{t,\lambda,\tau,k}
 &:=
 \hat\beta_{t,\lambda,k}
 \mathbf1\{|\hat\beta_{t,\lambda,k}|>\tau\},\\
 \widehat S_\tau
 &:=
 \{k:|\hat\beta_{t,\lambda,k}|>\tau\},\\
 \widehat{\mathcal G}_\tau
 &:=
 \{g:\widehat S_\tau\cap C_g\neq\varnothing\},\\
 \widehat j_g
 &:=
 \arg\max_{k\in C_g}|\hat\beta_{t,\lambda,k}|,
 \qquad g\in\widehat{\mathcal G}_\tau,
\end{aligned}
\end{equation}
breaking ties by the smallest index. 
Next we define the recovery targets. Write
\[
 S:=\{k:\beta_k^*\neq0\},\qquad
 S_g:=S\cap C_g,\qquad
 \mathcal G^*:=\{g:S_g\neq\varnothing\}.
\]
The different modes of recovery are as follows:
\begin{enumerate}
 \item \emph{Support recovery:}
 $\widehat S_\tau=S$.
 Signed-support recovery additionally requires
 \[
 \operatorname{sign}(\widetilde\beta_{t,\lambda,\tau})
 =\operatorname{sign}(\beta^*),
 \qquad \operatorname{sign}(0)=0.
 \]

 \item \emph{Active-group recovery:}
 $\widehat{\mathcal G}_\tau=\mathcal G^*$.

 \item \emph{Dominant-coordinate recovery:}
 correct active groups and $\widehat j_g=j_g^*$ for every
 $g\in\mathcal G^*$, where
 $j_g^*:=\arg\max_{k\in C_g}|\beta_k^*|$
 is assumed unique.

 \item \emph{Acceptable-representative recovery:}
 correct active groups and $\widehat j_g\in\mathcal A_g$ for every
 $g\in\mathcal G^*$, where a nonempty set
$\mathcal A_g\subseteq C_g$ is prescribed for each active group.
 These sets define the evaluation target and are not supplied
 to the selection rule.
\end{enumerate}

\paragraph{Signal separation.}
Define
\[
 \beta_{\min}:=\min_{k\in S}|\beta_k^*|,
 \qquad
 m_g^*:=\max_{k\in C_g}|\beta_k^*|,
 \qquad
 m_*:=\min_{g\in\mathcal G^*}m_g^*.
\]
For $g\in\mathcal G^*$, define the dominant and acceptable
representative gaps, respectively, by
\begin{equation}
\label{rec:eq:dominant-gap}
 \Delta_g:=
 |\beta_{j_g^*}^*|
 -\max_{k\in C_g\setminus\{j_g^*\}}|\beta_k^*|,
 \qquad
 \Delta_*:=\min_{g\in\mathcal G^*}\Delta_g,
\end{equation}
and
\begin{equation}
\label{rec:eq:acceptable-gap}
 \Gamma_g:=
 \max_{k\in\mathcal A_g}|\beta_k^*|
 -\max_{k\in C_g\setminus\mathcal A_g}|\beta_k^*|,
 \qquad
 \Gamma_*:=\min_{g\in\mathcal G^*}\Gamma_g.
\end{equation}
Set $\Delta_g=+\infty$ for singleton active groups and
$\Gamma_g=+\infty$ when $\mathcal A_g=C_g$.
All minima over empty index sets are $+\infty$.

Suppose $\|\hat\beta_{t,\lambda}-\beta^*\|_\infty\leq e$.
Each estimated magnitude then differs from its true value by at
most $e$, and each difference of competing magnitudes by at most
$2e$. Consequently, thresholding at $\tau=e$ separates all active
coordinates from zero when $\beta_{\min}>2e$, whereas detecting
the active groups requires only $m_*>2e$. The latter condition
requires one detectable coefficient per active group, rather
than every nonzero coefficient. Given correct groups,
$\Delta_*>2e$ identifies each dominant coordinate, while
$\Gamma_*>2e$ separates the best acceptable representative from
the best unacceptable one.

\begin{theorem}[Thresholded signed-support recovery]
\label{rec:thm:support}
Suppose the hypotheses of
Theorem~\ref{gc:thm:general-bounds} hold, including localization
when $r_0<\infty$, and
$\lambda_{\min}(\Sigma)\geq\rho_{\min}>0$.
With the same $r,\kappa,A,\mathcal E$, let
\begin{equation}
\label{rec:eq:delta-general}
 \delta_{t,\lambda}:=
 \frac1{\sqrt{\rho_{\min}}}
 \max\left\{
 r,\frac{A+\sqrt{A^2+4\kappa\mathcal E}}{2\kappa}
 \right\}.
\end{equation}
Then
$\|\hat\beta_{t,\lambda}-\beta^*\|_\infty
 \leq\delta_{t,\lambda}$.
For nonempty $S$,
\begin{equation}
\label{rec:eq:threshold-window}
 \delta_{t,\lambda}\leq\tau
 <\beta_{\min}-\delta_{t,\lambda}
\end{equation}
implies signed-support recovery.
For $S=\varnothing$, $\tau\geq\delta_{t,\lambda}$ implies
$\widetilde\beta_{t,\lambda,\tau}=0$.

Suppose an event $\mathcal H$, of probability at least
$1-\alpha$, satisfies these estimation hypotheses and
$\delta_{t,\lambda}\leq\bar\delta$ for a deterministic
$\bar\delta\geq0$.
The same conclusions then hold with probability at least
$1-\alpha$ when the threshold conditions use $\bar\delta$
in place of $\delta_{t,\lambda}$.
In particular, $\tau=\bar\delta$ gives signed-support recovery
when $\beta_{\min}>2\bar\delta$.
For eventually nonempty targets,
\[
 \alpha_n\to0,\qquad
 \bar\delta_n/\beta_{\min,n}\to0
\]
therefore suffice for signed-support consistency with
$\tau_n=\bar\delta_n$.
For empty targets, $\tau_n\geq\bar\delta_n$ suffices whenever
$\alpha_n\to0$.
\end{theorem}

The following corollary extends this result to other forms of recovery.

\begin{corollary}[Active groups and within-group representatives]
\label{rec:cor:groups}
Under the estimation hypotheses of
Theorem~\ref{rec:thm:support}, let $e\geq\delta_{t,\lambda}$
and use \eqref{rec:eq:selectors}. 

\begin{enumerate}
 \item If $e\leq\tau<m_*-e$, then
 $\widehat{\mathcal G}_\tau=\mathcal G^*$.
 For an empty active-group set, $\tau\geq e$ suffices.

 \item If the group condition in part~1 holds, the dominant
 coordinates are unique, and $\Delta_*>2e$, then
 $\widehat j_g=j_g^*$ for every $g\in\mathcal G^*$.

 \item If the group condition in part~1 holds and
 $\Gamma_*>2e$, then
 $\widehat j_g\in\mathcal A_g$ for every $g\in\mathcal G^*$.
\end{enumerate}
If each active group contains exactly one true nonzero coordinate,
the group condition alone gives
\[
 \{\widehat j_g:g\in\widehat{\mathcal G}_\tau\}=S,
\]
since $\Delta_g=m_g^*>2e$ in every nonsingleton active group.

On an event of probability at least $1-\alpha$ satisfying the
estimation hypotheses and
$\delta_{t,\lambda}\leq\bar\delta$ for a deterministic
$\bar\delta\geq0$, the choice
$\tau=\bar\delta$ gives the corresponding recovery probability
at least $1-\alpha$ under
\[
\begin{array}{ll}
 \text{active groups:}
   &m_*>2\bar\delta,\\
 \text{dominant coordinates:}
   &m_*>2\bar\delta,\quad\Delta_*>2\bar\delta,\\
 \text{acceptable representatives:}
   &m_*>2\bar\delta,\quad\Gamma_*>2\bar\delta.
\end{array}
\]
\end{corollary}

\begin{remark}
Consider a sequence of the preceding events with $\alpha_n\to0$
and use $\tau_n=\bar\delta_n$.
For eventually nonempty active-group sets,
sufficient consistency conditions are, respectively,
\[
\begin{array}{ll}
 \text{active groups:}
   &\bar\delta_n/m_{*,n}\to0,\\
 \text{dominant coordinates:}
   &\bar\delta_n/m_{*,n}\to0,\quad
    \bar\delta_n/\Delta_{*,n}\to0,\\
 \text{acceptable representatives:}
   &\bar\delta_n/m_{*,n}\to0,\quad
    \bar\delta_n/\Gamma_{*,n}\to0,
\end{array}
\]
with positive relevant gaps and ratios to infinite gaps
interpreted as zero. For empty active-group sets,
$\tau_n\geq\bar\delta_n$ suffices.
\end{remark}

\section{Examples}\label{sec:examples}
We now specialize the general results to linear and logistic regression models.

\subsection{Linear regression model}\label{sec:squared}

Let $y=X\beta^*+\varepsilon$ and take
\[
\mathcal L_n(\beta)=\frac1{2n}\|y-X\beta\|_2^2,
\qquad
\hat\beta_{t,\lambda}\in\arg\min_\beta
\left\{\frac1{2n}\|y-X\beta\|_2^2+\frac\lambda2P_t(\beta)\right\}.
\]

For squared loss,
$\mathcal D_n(\beta^*+\Delta,\beta^*)=\|X\Delta\|_2^2/(2n)$.
Under $\varepsilon\mid X\sim N(0,\sigma^2I_n)$, with $\sigma>0$, let
$b_j=\max_{k\in C_j}\|X_{\cdot k}\|_2/\sqrt n$ and $0<\eta<1$.
The condition
\begin{equation}\label{sq:eq:score-condition}
\lambda\geq4\sigma\left\{\sum_{j=1}^d\frac{2b_j^2}{n}\log\frac{2d|C_j|}{\eta}\right\}^{1/2}
\end{equation}
ensures $\mathbb P(\Omega_\lambda\mid X)\geq1-\eta$.

\begin{theorem}[Squared-loss estimation and prediction bounds]\label{sq:cor:bounds}
Assume the design hypotheses of Theorem~\ref{gc:thm:rsc-general}.
On the intersection of its event and $\Omega_\lambda$, put
\[
\kappa=\frac c2,\qquad
A=\frac{3\lambda}{4}\Psi_\Sigma(\mathcal K_{2\mathcal{E}/\lambda}(\beta^*)).
\]
Then
\[
\|\hat\beta_{t,\lambda}-\beta^*\|_\Sigma
\leq\max\left\{r_{\Sigma,\mathcal{E}},
\frac{A+\sqrt{A^2+4\kappa \mathcal{E}}}{2\kappa}\right\},
\]
and
\[
\frac1n\|X(\hat\beta_{t,\lambda}-\beta^*)\|_2^2
\leq2A\max\left\{r_{\Sigma,\mathcal{E}},
\frac{A+\sqrt{A^2+4\kappa \mathcal{E}}}{2\kappa}\right\}+2\mathcal{E}.
\]
If $\lambda_{\min}(\Sigma)\geq\rho_{\min}>0$, also
\[
\|\hat\beta_{t,\lambda}-\beta^*\|_2
\leq\frac1{\sqrt{\rho_{\min}}}
\max\left\{r_{\Sigma,\mathcal{E}},
\frac{A+\sqrt{A^2+4\kappa \mathcal{E}}}{2\kappa}\right\}.
\]
If $\varepsilon\mid X\sim N(0,\sigma^2I_n)$, with $\sigma>0$, and
$\lambda$ satisfies \eqref{sq:eq:score-condition}, the intersection event above has probability at least
$1-\eta-2e^{-u^2}$ for $0<u\leq c_0\sqrt n$.
\end{theorem}
\noindent The proof is given in Appendix~\ref{app:examples}.

Next, fix $0<\delta_y<1$, put $M_y=\|\beta^*\|_\Sigma$, and define
\begin{equation}\label{rec:eq:response-envelope}
V_{y,n}:=(K M_y+\sqrt2\,\sigma)^2\log(4n/\delta_y),
\qquad
\overline{\mathcal E}^{\,\mathrm{sq}}_t
:=\frac{a_t}{\lambda}(\sqrt{C_{\max}}+1)V_{y,n}.
\end{equation}

For fixed $t,\lambda>0$ and
$\lambda_{\min}(\Sigma)\geq\rho_{\min}>0$, set
\begin{align}
 \bar\Psi&:=\sqrt{C_{\max}/\rho_{\min}},\qquad
 \bar A:=\frac{3\lambda}{4}\bar\Psi,\qquad
 \kappa_{\mathrm{sq}}:=c/2,\nonumber\\
 \bar r^{\,\mathrm{sq}}_t
 &:=C_0\frac{\{P(\beta^*)+
       \overline{\mathcal E}^{\,\mathrm{sq}}_t/\lambda\}
                  \mu_\Sigma}{\sqrt n},\nonumber\\
 \bar\delta^{\,\mathrm{sq}}_t
 &:=\frac1{\sqrt{\rho_{\min}}}
 \max\left\{\bar r^{\,\mathrm{sq}}_t,
 \frac{\bar A+\sqrt{\bar A^2+
       4\kappa_{\mathrm{sq}}\overline{\mathcal E}^{\,\mathrm{sq}}_t}}
      {2\kappa_{\mathrm{sq}}}\right\}.
 \label{rec:eq:squared-delta}
\end{align}
The constant $c$ and lower-radius constant $C_0$ are those in
Theorem~\ref{gc:thm:rsc-general}.
For $t=\infty$, set the allowance to zero and use the limiting estimator.
For $L=0$, the allowance is also zero.

\begin{corollary}[Squared-loss support and representative recovery]
\label{rec:cor:squared}
Assume the design hypotheses of Theorem~\ref{gc:thm:rsc-general},
$\lambda_{\min}(\Sigma)\ge\rho_{\min}>0$, and
$\varepsilon\mid X\sim N(0,\sigma^2I_n)$, with $\sigma>0$.
Fix $t,\lambda>0$, $0<\eta,\delta_y<1$,
$0\leq\delta_X<1$, and $0<u\leq c_0\sqrt n$.
Suppose \eqref{sq:eq:score-condition} holds on a design event
of probability at least $1-\delta_X$.
With the quantities in \eqref{rec:eq:response-envelope} and
\eqref{rec:eq:squared-delta},
\begin{equation}\label{rec:eq:squared-error-event}
 \mathbb P\left\{
 \|\hat\beta_{t,\lambda}-\beta^*\|_\infty
       \le\bar\delta^{\,\mathrm{sq}}_t\right\}
 \ge1-\eta-\delta_X-\delta_y-2e^{-u^2}.
\end{equation}
Use $\tau=\bar\delta^{\,\mathrm{sq}}_t$ in
\eqref{rec:eq:selectors}. On the same event:
\begin{enumerate}
 \item $\beta_{\min}>2\bar\delta^{\,\mathrm{sq}}_t$ gives
 exact signed support for a nonempty target; an empty target
 is recovered without a signal condition.
 \item $m_*>2\bar\delta^{\,\mathrm{sq}}_t$ gives exact active groups.
 \item That group condition together with
 $\Delta_*>2\bar\delta^{\,\mathrm{sq}}_t$ gives the dominant
 coordinate in every active group, when those coordinates are unique.
 \item The group condition together with
 $\Gamma_*>2\bar\delta^{\,\mathrm{sq}}_t$ gives one acceptable
 representative per active group.
\end{enumerate}
Each applicable joint recovery event has at least the probability
in \eqref{rec:eq:squared-error-event}.
The same conclusions hold at complete mixing for
$\hat\beta_{\infty,\lambda}$ with
$\overline{\mathcal E}^{\,\mathrm{sq}}_\infty=0$.
At complete mixing or when $L=0$, $\delta_y$ may be omitted
from the probability bound.
\end{corollary}

\paragraph{Explicit consistency conditions and the role of diffusion.}
The additive bound gives
\begin{align}
 \bar\delta^{\,\mathrm{sq}}_t\le\frac1{\sqrt{\rho_{\min}}}
 \left\{
 C_0\frac{P(\beta^*)\mu_\Sigma}{\sqrt n}
 +C_0\frac{\overline{\mathcal E}^{\,\mathrm{sq}}_t\mu_\Sigma}
                    {\lambda\sqrt n}
 +\frac{3\lambda\bar\Psi}{4\kappa_{\mathrm{sq}}}
 +\sqrt{\frac{\overline{\mathcal E}^{\,\mathrm{sq}}_t}
                     {\kappa_{\mathrm{sq}}}}
 \right\}.
 \label{rec:eq:squared-separated}
\end{align}
Consider a sequence satisfying the hypotheses of
Corollary~\ref{rec:cor:squared}, with uniformly bounded $K$
and eventually nonempty targets. Choose $c,C_0,c_0$ uniformly
over the sequence. The following four conditions are sufficient for
$\bar\delta^{\,\mathrm{sq}}_{t_n}/\beta_{\min,n}\to0$:

\begin{align}
 &\frac{P(\beta^*)\mu_\Sigma}
      {\sqrt{n\rho_{\min}}\,\beta_{\min}}\to0,\qquad
 \frac{\overline{\mathcal E}^{\,\mathrm{sq}}_t\mu_\Sigma}
      {\lambda\sqrt{n\rho_{\min}}\,\beta_{\min}}\to0,\nonumber\\
 &\frac{\lambda\bar\Psi}
      {\kappa_{\mathrm{sq}}\sqrt{\rho_{\min}}\,\beta_{\min}}\to0,
 \qquad
 \frac{\overline{\mathcal E}^{\,\mathrm{sq}}_t}
      {\kappa_{\mathrm{sq}}\rho_{\min}\beta_{\min}^2}\to0 .
 \label{rec:eq:squared-support-rates}
\end{align}

If also $\eta_n,\delta_{X,n},\delta_{y,n}\to0$ and
$u_n\to\infty$ with $u_n\le c_0\sqrt n$, the failure bound tends
to zero, proving signed-support consistency. This follows by
dividing \eqref{rec:eq:squared-separated} by $\beta_{\min}$:
the first three terms vanish by the first three conditions and
the last is the square root of the fourth, up to fixed constants.
The probability conclusion then follows from
Theorem~\ref{rec:thm:support}.
The term $\beta_{\min}$ can be replaced by $m_*$ for group consistency,
by $\min\{m_*,\Delta_*\}$ for dominant-coordinate consistency,
or by $\min\{m_*,\Gamma_*\}$ for acceptable-representative consistency,
with the relevant positive gaps and uniqueness assumptions.
The identical division and Corollary~\ref{rec:cor:groups} prove
these assertions.

\subsubsection{Comparison with existing exclusive-Lasso bounds}
\label{sec:exclusive-rate-comparison}

We now give a sparsity-dependent bound for the limiting
exclusive estimator and compare it with the bounds of
\citet{CampbellAllen2017} on a common bounded-design model.
The following lemma controls the compatibility factor when
the two groups have equal total coefficient magnitudes.

\begin{lemma}[Compatibility for two groups]
\label{cmp:lem:balanced-geometry}
Suppose the predictor partition consists of two groups
$C_1,C_2$, and
\[
 \|\beta^*_{C_1}\|_1=\|\beta^*_{C_2}\|_1>0.
\]
Let $S=\operatorname{supp}(\beta^*)$ and $s=|S|$.
Every $\Delta\in\mathcal K_0(\beta^*)$ satisfies
\begin{equation}
 \|\Delta_{S^c}\|_1
 \leq(3+2\sqrt2)\|\Delta_S\|_1.
 \label{cmp:eq:balanced-cone}
\end{equation}
Consequently,
\[
 \Psi_{I_p}\bigl(\mathcal K_0(\beta^*)\bigr)
 \leq(4+2\sqrt2)\sqrt s.
\]
\end{lemma}

\begin{proposition}[Estimation and prediction under a Rademacher design]
\label{cmp:prop:exclusive-rates}
Let $C_1,C_2$ have equal size $m\geq2$, so that $p=2m$.
Suppose the entries of $X$ are independent Rademacher variables
and
\[
 y=X\beta^*+\varepsilon,\qquad
 \varepsilon\mid X\sim N(0,\sigma^2I_n),
 \qquad \sigma>0.
\]
Fix a deterministic target satisfying
\[
 \|\beta^*_{C_1}\|_1=\|\beta^*_{C_2}\|_1>0,
\]
and write
\[
 R=P(\beta^*),\qquad
 s=|\operatorname{supp}(\beta^*)|.
\]
For $0<\eta<1$, set
\[
 \lambda=8\sigma
 \sqrt{\frac{\log(2p/\eta)}{n}},
\]
and let
\[
 \hat\beta_{\infty,\lambda}
 \in\arg\min_{\beta\in\mathbb R^p}
 \left\{
 \frac1{2n}\|y-X\beta\|_2^2+\frac{\lambda}{2}P(\beta)
 \right\}.
\]
There are universal constants $C,c_*>0$ such that, with
probability at least $1-\eta-2e^{-c_*n}$,
\begin{equation}
 \max\left\{
 \|\hat\beta_{\infty,\lambda}-\beta^*\|_2^2,\,
 \frac1n\|X(\hat\beta_{\infty,\lambda}-\beta^*)\|_2^2
 \right\}
 \leq
 C(R^2+\sigma^2s)\frac{\log(2p/\eta)}{n}.
 \label{eq:exclusive-rate-comparison}
\end{equation}
For an independent predictor $X_0$ with the same distribution
as a design row,
\[
 \mathbb E\!\left[
 \{X_0^\top(\hat\beta_{\infty,\lambda}-\beta^*)\}^2
 \,\middle|\,X,y
 \right]
 =
 \|\hat\beta_{\infty,\lambda}-\beta^*\|_2^2,
\]
so the same bound controls prediction of the conditional mean
at a new observation.
\end{proposition}

The proofs are given in
Appendix~\ref{app:exclusive-rate-comparison}.

For sequences with $p\to\infty$, bounded $R$, and fixed
$\sigma>0$, taking $\eta=p^{-2}$ gives squared estimation
and prediction errors of order
$O_{\mathbb P}(s\log p/n)$.
Thus $s\log p=o(n)$ is sufficient for consistency.

On the same model, the expectation bounds in Theorems~1--2
and Corollary~1 of \citet{CampbellAllen2017} have order
$\{\log p/n\}^{1/2}$ when $R$ and $\sigma$ are fixed.
Their prediction argument uses a constrained formulation
with penalty $P(\beta)^2/2$ and radius $R^2/2$.
Proposition~\ref{cmp:prop:exclusive-rates} therefore gives
a sharper error-bound order for the norm-penalized estimator
when the support size is fixed.
Both analyses yield consistency when $\log p=o(n)$ in this
case; the improvement concerns the rate guaranteed by the
bounds.

\subsection{Logistic regression}\label{sec:logistic}

Let $\sigma(s):=(1+e^{-s})^{-1}$ denote the logistic function.
Conditionally on $X$, assume that $y_1,\ldots,y_n$ are independent
and satisfy
\[
y_i\mid X\sim
\operatorname{Bernoulli}\bigl(\sigma(X_i^\top\beta^*)\bigr).
\]

Next we define the empirical logistic loss as follows:
\[ \mathcal L_n(\beta) = \frac1n\sum_{i=1}^n \left\{ \log(1+e^{X_i^\top\beta})-y_iX_i^\top\beta \right\}. \]
The heat-flow estimator is
\[ \hat\beta_{t,\lambda} \in \arg\min_{\beta\in\mathbb R^p} \left\{ \mathcal L_n(\beta)+\frac{\lambda}{2}P_t(\beta) \right\}. \]
We retain the error $\hat\Delta$ and allowance $\mathcal E$ defined in
Section~\ref{sec:theory}. For logistic loss, the second derivative can be arbitrarily small.
We therefore use the local curvature bound in
Lemma~\ref{gc:lem:logistic-lower}.

For $0<\eta<1$, write $b_j=\max_{k\in C_j}\|X_{\cdot k}\|_2/\sqrt n$.
A sufficient score choice is
\begin{equation}\label{gc:eq:logistic-score-choice}
\lambda\geq4\left\{
\sum_{j=1}^d\frac{b_j^2}{2n}
\log\frac{2d|C_j|}{\eta}\right\}^{1/2}.
\end{equation}

\begin{theorem}[Logistic estimation and prediction bounds]
\label{gc:thm:logistic-bounds}
Assume the design hypotheses of Theorem~\ref{gc:thm:rsc-general},
with $K\geq1$, and the logistic response model.
Fix a deterministic target with $\|\beta^*\|_\Sigma\leq M<\infty$,
where $M\geq0$, and fix $t\geq0$ and $0<r_0<\infty$.
There exist constants $C_{\mathrm{log}},c_{\mathrm{log}}>0$ depending
only on $K$, and $\kappa_{\mathrm{log}}>0$ depending only on
$K,M,r_0$, and an event $\mathcal A_{\mathrm{log}}$ with
probability at least $1-e^{-c_{\mathrm{log}}n}$ such that the following conditions yield the estimation and prediction bounds. Define 
\[
\widetilde r_{\Sigma,\mathcal E}
:=C_{\mathrm{log}}
\frac{\{P(\beta^*)+\mathcal E/\lambda\}\mu_\Sigma}{\sqrt n},
\qquad
A:=\frac{3\lambda}{4}
\Psi_\Sigma(\mathcal K_{2\mathcal E/\lambda}(\beta^*)),
\]
\[
q_{\mathcal E}:=
\frac{A+\sqrt{A^2+4\kappa_{\mathrm{log}}\mathcal E}}
{2\kappa_{\mathrm{log}}},\qquad
B_{\mathcal E}:=\max\{\widetilde r_{\Sigma,\mathcal E},q_{\mathcal E}\}.\]
On $\mathcal A_{\mathrm{log}}\cap\Omega_\lambda$, suppose
\begin{equation}\label{gc:eq:logistic-localization}
\widetilde r_{\Sigma,\mathcal E}<r_0,
\qquad Ar_0+\mathcal E<\kappa_{\mathrm{log}}r_0^2.
\end{equation}
Then
\begin{align}
\|\hat\beta_{t,\lambda}-\beta^*\|_\Sigma
&\leq B_{\mathcal E}<r_0,\label{gc:eq:logistic-estimation}\\
\mathcal D_n(\hat\beta_{t,\lambda},\beta^*)
&\leq A B_{\mathcal E}+\mathcal E.
\label{gc:eq:logistic-prediction}
\end{align}
If $\lambda_{\min}(\Sigma)\geq\rho_{\min}>0$, then also
$\|\hat\beta_{t,\lambda}-\beta^*\|_2
\leq B_{\mathcal E}/\sqrt{\rho_{\min}}$.
For $p_i^*=\sigma(X_i^\top\beta^*)$ and
$\hat p_i=\sigma(X_i^\top\hat\beta_{t,\lambda})$, these bounds imply
\begin{align}
\frac1n\sum_i\operatorname{kl}(p_i^*,\hat p_i)
&\leq A B_{\mathcal E}+\mathcal E,
\label{gc:eq:logistic-kl}\\
\frac1n\sum_i(\hat p_i-p_i^*)^2
&\leq\tfrac12(A B_{\mathcal E}+\mathcal E),
\label{gc:eq:logistic-probability-prediction}
\end{align}
where
$\operatorname{kl}(p,q)=p\log(p/q)+(1-p)\log\{(1-p)/(1-q)\}$ is the KL divergence between Bernoulli distributions with parameters \(p\) and \(q\).

If
\eqref{gc:eq:logistic-score-choice} holds, then
\[
\mathbb P(\mathcal A_{\mathrm{log}}\cap\Omega_\lambda)
\geq1-\eta-e^{-c_{\mathrm{log}}n}.
\]
On this event the conclusions hold whenever
\eqref{gc:eq:logistic-localization} holds.

\end{theorem}
\noindent The proof is given in Appendix~\ref{app:examples}.

\paragraph{Logistic support and representative recovery.}
Fix $t,\lambda>0$ and
$0<\rho_{\min}\leq\lambda_{\min}(\Sigma)$, and use the constants
of Theorem~\ref{gc:thm:logistic-bounds}. The fitted allowance satisfies
\begin{equation}\label{gc:eq:deterministic-heat-allowance}
\mathcal E\leq\overline{\mathcal E}_t
:=\frac{2(\log2)a_t}{\lambda}(\sqrt{C_{\max}}+1).
\end{equation}
Define
\[
\bar\Psi:=\sqrt{C_{\max}/\rho_{\min}},\qquad
\bar A:=\frac{3\lambda}{4}\bar\Psi,\qquad
\bar r_t:=C_{\mathrm{log}}
\frac{\{P(\beta^*)+\overline{\mathcal E}_t/\lambda\}\mu_\Sigma}{\sqrt n},
\]
\[
\bar q_t:=
\frac{\bar A+\sqrt{\bar A^2+
4\kappa_{\mathrm{log}}\overline{\mathcal E}_t}}
{2\kappa_{\mathrm{log}}},\qquad
\bar B_t:=\max\{\bar r_t,\bar q_t\}.
\]
Set
\begin{equation}\label{rec:eq:logistic-delta}
 \bar\delta^{\,\mathrm{log}}_t
 :=\frac{\bar B_t}{\sqrt{\rho_{\min}}}
 =\frac1{\sqrt{\rho_{\min}}}
 \max\left\{\bar r_t,
   \frac{\bar A+\sqrt{\bar A^2+
           4\kappa_{\mathrm{log}}\overline{\mathcal E}_t}}
        {2\kappa_{\mathrm{log}}}\right\}.
\end{equation}

The following corollary gives the recovery guarantees.

\begin{corollary}[Logistic support and representative recovery]
\label{rec:cor:logistic}
Assume the design and response hypotheses of
Theorem~\ref{gc:thm:logistic-bounds},
$\lambda_{\min}(\Sigma)\geq\rho_{\min}>0$,
and a fixed deterministic target with $\|\beta^*\|_\Sigma\leq M$.
Fix $t,\lambda>0$, $0<r_0<\infty$, $0<\eta<1$, and
$0\leq\delta_X<1$.
Suppose \eqref{gc:eq:logistic-score-choice} holds on an event
of probability at least $1-\delta_X$. Assume the deterministic
localization inequalities
\begin{equation}\label{rec:eq:logistic-localization}
 \bar r_t<r_0,\qquad
 \bar A r_0+\overline{\mathcal E}_t
       <\kappa_{\mathrm{log}}r_0^2 .
\end{equation}
Then
\begin{equation}\label{rec:eq:logistic-error-event}
 \mathbb P\left\{
 \|\hat\beta_{t,\lambda}-\beta^*\|_\infty
        \le\bar\delta^{\,\mathrm{log}}_t\right\}
 \ge1-\eta-\delta_X-e^{-c_{\mathrm{log}}n}.
\end{equation}
Use $\tau=\bar\delta^{\,\mathrm{log}}_t$ in
\eqref{rec:eq:selectors}. On the same event:
\begin{enumerate}
 \item $\beta_{\min}>2\bar\delta^{\,\mathrm{log}}_t$ gives
 exact signed support for a nonempty target; an empty target
 requires no signal condition.
 \item $m_*>2\bar\delta^{\,\mathrm{log}}_t$ gives exact active groups.
 \item That group condition and
 $\Delta_*>2\bar\delta^{\,\mathrm{log}}_t$ give dominant-coordinate
 recovery when the dominant coordinates are unique.
 \item The group condition and
 $\Gamma_*>2\bar\delta^{\,\mathrm{log}}_t$ give one acceptable
 representative per active group.
\end{enumerate}
Each applicable joint recovery event has at least the probability
in \eqref{rec:eq:logistic-error-event}. At complete mixing use
$\overline{\mathcal E}_\infty=0$ and the corresponding localization
conditions. One may replace \eqref{rec:eq:logistic-localization}
by an event of probability at least $1-\delta_{\mathrm{loc}}$
on which the actual localization conditions
\eqref{gc:eq:logistic-localization} hold. In that case, the
probability lower bound in
\eqref{rec:eq:logistic-error-event}, and the corresponding
recovery probability lower bounds, become
\[
1-\eta-\delta_X-\delta_{\mathrm{loc}}
-e^{-c_{\mathrm{log}}n}.
\]
\end{corollary}

For a sequence satisfying the hypotheses of
Corollary~\ref{rec:cor:logistic}, with $n\to\infty$,
eventually nonempty supports and fixed $K,M,r_0$, the four
conditions in \eqref{rec:eq:squared-support-rates}, with
$\overline{\mathcal E}^{\,\mathrm{sq}}_t$ replaced by
$\overline{\mathcal E}_t$ and $\kappa_{\mathrm{sq}}$ by
$\kappa_{\mathrm{log}}$, imply
$\bar\delta^{\,\mathrm{log}}_{t_n}/\beta_{\min,n}\to0$.
If $\eta_n,\delta_{X,n}\to0$, the rule with
$\tau_n=\bar\delta^{\,\mathrm{log}}_{t_n}$ is therefore
signed-support consistent. When the corollary's alternative
localization event is used, also require
$\delta_{\mathrm{loc},n}\to0$.
Replacing $\beta_{\min}$ by $m_*$,
$\min\{m_*,\Delta_*\}$ or $\min\{m_*,\Gamma_*\}$ gives
the corresponding group, dominant-coordinate or
acceptable-representative consistency, under the stated
positive-gap and uniqueness assumptions.

\section{Discussion}
\label{sec:discussion}

We have developed a heat-flow approach to exclusive regularization
that incorporates relationships among predictors through a weighted
graph. The proposed normalization yields a convex family of penalties
whose long-time limit is the exclusive Lasso norm associated with the
connected components of the graph. At finite diffusion times, the
penalty retains information about the internal connectivity of these
components, allowing it to distinguish coefficient configurations
that are treated identically by ordinary exclusive regularization.
The construction thus provides a connection between graph diffusion
and within-group competition, complementary to earlier heat-flow
approaches directed towards group selection.

One limitation of our approach concerns the specification of the predictor
graph. Our analysis treats the graph as fixed, with groups identified
by its connected components. In applications, however, edges and
their weights may be constructed from empirical similarities,
correlations, or other estimated relationships. The theory does not
account for uncertainty in this construction. Moreover, connected
components need not coincide with communities identified by weaker
notions of network separation. These issues are relevant both to
the interpretation of the limiting exclusive penalty and to the
choice of diffusion time.

Proposition~\ref{cmp:prop:exclusive-rates} illustrates how
controlling the compatibility factor in terms of support size
allows the general bounds to yield sharper estimation and
prediction rates for the limiting exclusive-norm estimator.
The balanced two-group setting provides a concrete instance
of this argument. A natural next step is to develop analogous
bounds for more general group structures and signal
configurations, and for the finite-time diffusion penalties,
by studying the corresponding restricted error geometry.
Related questions concern the optimal sample complexity for
support and representative recovery, and conditions for
support recovery by the unthresholded penalized estimator.

A second direction is to characterize when finite diffusion offers
a statistical advantage over the limiting exclusive Lasso. This
requires understanding how graph topology, edge weights, and
diffusion time interact with the covariance structure and the
configuration of the true coefficients. In particular, identifying
conditions under which network-sensitive competition improves
estimation or selection would provide a more direct statistical
justification for retaining finite-time graph information.

Finally, extensions to data-dependent or partially observed
predictor graphs, together with principled selection of diffusion
time and regularization strength, remain important. It would also
be useful to understand the effect of approximating the heat kernel
computationally, to develop guarantees for dependent observations,
and to consider overlapping or more general grouping structures.
These questions would extend the present framework from a
fixed-graph representation of exclusive regularization towards
statistical procedures that learn and exploit predictor relationships
from data.

\section*{Disclosure of AI Use}

GPT 6 was used to assist with reviewing the manuscript, checking mathematical arguments, and copyediting.
The authors have independently verified the content and take full responsibility for its correctness.

\section*{Acknowledgements}
Subhro Ghosh was supported in part by the NUS Dean’s Chair Associate Professorship E-146-00-0037-01 and the Singapore MOE grants A-8002014-00-00, A-8003802-00-00 and A-8005027-00-00. Soumendu Sundar Mukherjee was supported by the Prime Minister Early Career Research Grant ANRF/ECRG/2024/006704/PMS from the Anusandhan National Research Foundation, Govt.~of India.

\bibliographystyle{plainnat}
\bibliography{ex_lasso}

\clearpage
\appendix
\section{Proofs of the main results}\label{sec:proofs}

\subsection{Elementary penalty properties}\label{app:penalty-properties}
\paragraph{Dual norm.}
To verify \eqref{ex:eq:dual}, groupwise duality gives
\[
\sup_{P(\beta)\leq1}\langle z,\beta\rangle
=\sup_{\substack{a_j\geq0\\\sum_j a_j^2\leq1}}
\sum_j a_j\|z_{C_j}\|_\infty
=\left(\sum_j\|z_{C_j}\|_\infty^2\right)^{1/2}.
\]
\paragraph{Norm property of the diffusion penalty.}
For finite $t\geq0$, the entries of $H_t$ are nonnegative.
Indeed, if $m$ is at least the largest weighted degree, the power
series for $e^{t(mI-L)}$ is entrywise nonnegative and
$H_t=e^{-tm}e^{t(mI-L)}$. Applying $H_t$ to
$|\beta+\gamma|\leq|\beta|+|\gamma|$ and taking the weighted
Euclidean norm proves the triangle inequality for $P_t$.
Absolute homogeneity is immediate, and $H_t$ is invertible, so
$P_t(\beta)=0$ implies $\beta=0$.
\paragraph{Coercivity.}
For every $t\geq0$,
\begin{equation}\label{rec:eq:penalty-coercivity}
P_t(b)\ge\frac{P(b)}{\sqrt{C_{\max}}}
\ge\frac{\|b\|_2}{\sqrt{C_{\max}}}.
\end{equation}
Indeed, let $\Pi$ be the component-averaging orthogonal projection.
Since $(H_t)_{ii}\le1$ and $H_t=\Pi+H_t(I-\Pi)$ has orthogonal
ranges in this decomposition,
\begin{align*}
P_t(b)^2
&=\sum_i\frac{(H_t|b|)_i^2}{(H_t)_{ii}}
\ge\|H_t|b|\|_2^2
\ge\|\Pi|b|\|_2^2\\
&=\sum_g\frac{\|b_{C_g}\|_1^2}{|C_g|}
\ge\frac{P(b)^2}{C_{\max}}
\ge\frac{\|b\|_2^2}{C_{\max}} .
\end{align*}

\subsection{Recovery of component sizes}
The diagonal entry is the squared length of $H_{t/2}e_i$. The part of $e_i$ constant on its component survives indefinitely; the orthogonal part accounts for the entire finite-time discrepancy.

\begin{lemma}[Recovery of group sizes]\label{group_size_Est}
For $i\in C_j$ and $t\geq0$,
\[
\frac1{\mathbf C_i}\leq(H_t)_{ii}\leq1,
\qquad 1\leq\hat{\mathbf C}_i\leq\mathbf C_i,
\qquad (H_t)_{ii}\longrightarrow\frac1{\mathbf C_i}
\quad\text{as }t\to\infty.
\]
If $L\ne0$, then
\[
|\hat{\mathbf C}_i-\mathbf C_i|<\mathbf C_i^2e^{-t\lambda_g}.
\]
If $L=0$, then $\hat{\mathbf C}_i=\mathbf C_i=1$ for every $i$ and $t$.
\end{lemma}
\begin{proof}
Let $e_i$ be the $i$-th standard basis vector. For $i\in C_j$,
\[
(H_t)_{ii}=e_i^\top H_te_i
\longrightarrow e_i^\top\left(\frac1{|C_j|}\sum_{k\in C_j}e_k\right)
=\frac1{\mathbf C_i}.
\]
Suppose $L\ne0$ and decompose
\[
e_i=g+\ell,\qquad g:=\frac{e_{C_j}}{|C_j|},\qquad
\ell:=e_i-g\perp\ker L.
\]
Since $H_{t/2}g=g$ and $g\perp H_{t/2}\ell$,
\[
(H_t)_{ii}=\|H_{t/2}e_i\|_2^2
=\frac1{\mathbf C_i}+\|H_{t/2}\ell\|_2^2.
\]
Also $\|H_{t/2}e_i\|_2\leq\|e_i\|_2=1$. This proves the bounds on
$(H_t)_{ii}$ and, by taking reciprocals, those on $\hat{\mathbf C}_i$.
Using the spectral bound on $\ell$, we obtain
\begin{align*}
|\hat{\mathbf C}_i-\mathbf C_i|
&=\left|\frac1{\mathbf C_i^{-1}+\|H_{t/2}\ell\|_2^2}
-\frac1{\mathbf C_i^{-1}}\right|\\
&=\frac{\|H_{t/2}\ell\|_2^2}
{(\mathbf C_i^{-1}+\|H_{t/2}\ell\|_2^2)\mathbf C_i^{-1}}\\
&\leq\mathbf C_i^2e^{-t\lambda_g}\|\ell\|_2^2
<\mathbf C_i^2e^{-t\lambda_g},
\end{align*}
since $\|\ell\|_2^2=1-1/|C_j|<1$.
If $L=0$, then $H_t=I_p$ and every component is a singleton.
\end{proof}

\subsection{Heat-flow approximation}\label{sec:heat}
The two objectives have the same loss term. Their difference is therefore
controlled entirely by the approximation of $P$ by $P_t$.

\begin{lemma}[Objective approximation]\label{gc:risk_approx}
For $L\ne0$ and every $\beta\in\mathbb R^p$,
\[ \begin{aligned}
&|\mathcal F_{t,\lambda}(\beta)-\mathcal F_{\infty,\lambda}(\beta)|\\
&\leq \frac{\lambda e^{-t\lambda_g}\|\beta\|_2 C_{\max} \sqrt{ C_{\max}^2(1+16e^{-2t\lambda_g}) +16 +32C_{\max}e^{-t\lambda_g} }}{4}. 
\end{aligned} \]
\end{lemma}
\begin{proof}
Write $|\beta|=g+\ell$, where $g$ is the orthogonal projection onto $\ker L$, and set $W_t=\operatorname{diag}(\sqrt{\hat{\mathbf C}_i})$ and $W_\infty=\operatorname{diag}(\sqrt{\mathbf C_i})$. Then $P_t(\beta)=\|W_t(g+H_t\ell)\|_2$ and $P(\beta)=\|W_\infty g\|_2$. The reverse triangle inequality and Lemma~\ref{group_size_Est} give
\begin{align*}
|P_t(\beta)-P(\beta)|
&\leq\|W_t H_t\ell\|_2+\|(W_t-W_\infty)g\|_2\\
&\leq e^{-t\lambda_g}\bigl(\sqrt{C_{\max}}\|\ell\|_2+
                 \tfrac12 C_{\max}^2\|g\|_2\bigr).
\end{align*}
Indeed, $\|H_t\ell\|_2\leq e^{-t\lambda_g}\|\ell\|_2$, and rationalizing the difference of the two square-root weights gives a denominator of at least two. The losses cancel; multiplying by $\lambda/2$ and using $\|g\|_2^2+\|\ell\|_2^2=\|\beta\|_2^2$ yields an upper bound of
\[
\tfrac\lambda4 e^{-t\lambda_g}
\sqrt{C_{\max}^4+4C_{\max}}\,\|\beta\|_2.
\]
Since $C_{\max}\geq1$, this coefficient is at most $a_t$. For $L=0$ the two penalties agree exactly.
\end{proof}

\begin{lemma}[Comparison with the limiting objective]\label{gc:lem:objective-transfer}
For every $\beta\in\mathbb R^p$,
\[ \mathcal F_{\infty,\lambda}(\hat\beta_{t,\lambda}) \leq \mathcal F_{\infty,\lambda}(\beta) +\mathcal{E}(\hat\beta_{t,\lambda})+\mathcal{E}(\hat\beta_{\infty,\lambda}). \]
\end{lemma}
\begin{proof}[Proof of Lemma~\ref{gc:lem:objective-transfer}]
By Lemma~\ref{gc:risk_approx} and optimality,
\begin{align*}
\mathcal F_{\infty,\lambda}(\hat\beta_{t,\lambda})
&\leq\mathcal F_{t,\lambda}(\hat\beta_{t,\lambda})+\mathcal{E}(\hat\beta_{t,\lambda})\\
&\leq\mathcal F_{t,\lambda}(\hat\beta_{\infty,\lambda})+\mathcal{E}(\hat\beta_{t,\lambda})\\
&\leq\mathcal F_{\infty,\lambda}(\hat\beta_{\infty,\lambda})
+\mathcal{E}(\hat\beta_{t,\lambda})+\mathcal{E}(\hat\beta_{\infty,\lambda})\\
&\leq\mathcal F_{\infty,\lambda}(\beta)
+\mathcal{E}(\hat\beta_{t,\lambda})+\mathcal{E}(\hat\beta_{\infty,\lambda}).
\end{align*}
\end{proof}

\subsection{Localized RSC}

This part of the argument concerns only the design matrix and
does not depend on the loss. We first bound the restricted error
set in the exclusive norm, then use this bound to control the
Gaussian width of its normalized directions. For a nonempty set
$\mathcal V\subseteq\mathbb R^p$, its Gaussian width is
\[
w(\mathcal V):=\mathbb E\sup_{v\in\mathcal V}\langle g,v\rangle,
\qquad g\sim N(0,I_p).
\]
A matrix deviation inequality for independent sub-Gaussian rows
then converts this width bound into a uniform comparison between
the empirical and population quadratic forms on the restricted
error set.

\begin{lemma}[Radius bound]\label{gc:lem:radius-general}
For every $\Delta\in\mathcal K_{2\mathcal{E}/\lambda}(\beta^*)$,
\[ \|\Delta\|_2\leq P(\Delta)\leq R_{\mathcal{E}}, \qquad R_{\mathcal{E}}:=4(P(\beta^*)+\mathcal{E}/\lambda). \]
\end{lemma}
\begin{proof}
By the triangle inequality and the definition of the error set,
\[
P(\Delta)-P(\beta^*)\leq P(\beta^*+\Delta)
\leq P(\beta^*)+\tfrac12P(\Delta)+2\mathcal{E}/\lambda.
\]
Rearranging gives $P(\Delta)\leq4(P(\beta^*)+\mathcal{E}/\lambda)=R_{\mathcal{E}}$.
Finally,
\[
\|\Delta\|_2^2=\sum_j\|\Delta_{C_j}\|_2^2
\leq\sum_j\|\Delta_{C_j}\|_1^2=P(\Delta)^2.
\]
\end{proof}

\begin{lemma}[Localized singular-value bound for sub-Gaussian rows]
\label{gc:lem:matrix-deviation}
Let $Y$ have rows $Y_i^\top$ as above and let $\mathcal V\subseteq S^{p-1}$ be any fixed nonempty set.
For every $u>0$, with probability at least $1-2e^{-u^2}$,
\[ \sup_{v\in \mathcal V} \left|\frac{\|Yv\|_2}{\sqrt n}-1\right| \leq CK^2\frac{w(\mathcal V)+u}{\sqrt n}, \]
where $C>0$ is a universal constant.
\end{lemma}
\begin{proof}
Apply \citet[Theorem~1.4]{Liaw2017} to the closure of $\mathcal V$. Passing to the closure does not change either supremum, by continuity. Its radius is one, and all its elements have unit norm. Thus with probability at least $1-e^{-u^2}$ the unnormalized deviation is bounded by $CK^2\{w(\mathcal V)+u\}$. Division by $\sqrt n$ gives the asserted, slightly weaker probability bound. This form of the theorem uses Gaussian width together with the radius term $u$; symmetry of $\mathcal V$ is not required.
\end{proof}

\begin{lemma}[Gaussian width bound]\label{gc:lem:width}
For $\mathcal{E}\geq0$ and $r>0$, put $R_{\mathcal{E}}:=4(P(\beta^*)+\mathcal{E}/\lambda)$ and define
\[T_{r,\mathcal{E}}^\Sigma:=\left\{\frac{\Delta}{\|\Delta\|_\Sigma}:\Delta\in\mathcal K_{2\mathcal{E}/\lambda}(\beta^*),\ \|\Delta\|_\Sigma\geq r\right\},\]
\[\mathcal V_{r,\mathcal{E}}:=\{\Sigma^{1/2}v:\|v\|_\Sigma=1,\ P(v)\leq R_{\mathcal{E}}/r\}.\]

Then $\Sigma^{1/2}T_{r,\mathcal{E}}^\Sigma\subseteq \mathcal V_{r,\mathcal{E}}\subseteq S^{p-1}$.
If $\mathcal V_{r,\mathcal{E}}$ is nonempty, then
\begin{equation}\label{gc:eq:width-general}
w(\mathcal V_{r,\mathcal{E}})\leq\frac{R_{\mathcal{E}}}{r}\mu_\Sigma.
\end{equation}
\end{lemma}
\begin{proof}
Let $v\in T_{r,\mathcal{E}}^\Sigma$. 
Then $v=\Delta/\|\Delta\|_\Sigma$ for some $\Delta\in\mathcal K_{2\mathcal{E}/\lambda}(\beta^*)$ with $\|\Delta\|_\Sigma\geq r$. 
The radius argument of Lemma \ref{gc:lem:radius-general} gives
\[P(v)=\frac{P(\Delta)}{\|\Delta\|_\Sigma}\leq\frac{4(P(\beta^*)+\mathcal{E}/\lambda)}{r}=\frac{R_{\mathcal{E}}}{r}.\]

Moreover,
\[\|\Sigma^{1/2}v\|_2^2=v^T\Sigma v=\|v\|_\Sigma^2=1.\]

Thus $\Sigma^{1/2}v\in \mathcal V_{r,\mathcal{E}}$, proving the first inclusion.
The same norm identity shows $\mathcal V_{r,\mathcal{E}}\subseteq S^{p-1}$.

For the width bound, duality gives
\begin{align*}
w(\mathcal V_{r,\mathcal{E}})
&=\mathbb E\sup_{\substack{\|v\|_\Sigma=1\\P(v)\leq R_{\mathcal{E}}/r}} \langle g,\Sigma^{1/2}v\rangle\\
&=\mathbb E\sup_{\substack{\|v\|_\Sigma=1\\P(v)\leq R_{\mathcal{E}}/r}} \langle\Sigma^{1/2}g,v\rangle\\
&\leq\mathbb E\sup_{\substack{\|v\|_\Sigma=1\\P(v)\leq R_{\mathcal{E}}/r}} P^*(\Sigma^{1/2}g)P(v)\\
&\leq\frac{R_{\mathcal{E}}}{r}\mathbb E P^*(\Sigma^{1/2}g)=\frac{R_{\mathcal{E}}}{r}\mu_\Sigma.
\end{align*}
\end{proof}

\begin{proof}[Proof of Theorem~\ref{gc:thm:rsc-general}]
The event will be constructed before either $\lambda$ or the allowance is chosen. This order matters when the gradient threshold is selected from the observed columns or the allowance involves fitted coefficients.
Define the fixed symmetric set
\[ \mathcal V_*:= \left\{ \Sigma^{1/2}v: \|v\|_\Sigma=1,\quad P(v)\leq\frac{4\sqrt n}{C_0\mu_\Sigma} \right\}. \]

Since $\|\Sigma^{1/2}v\|_2=\|v\|_\Sigma$, we have $\mathcal V_*\subseteq S^{p-1}$.
For the moment suppose $\mathcal V_*$ is nonempty (the empty case is treated below). The duality argument of Lemma \ref{gc:lem:width} gives
\[ w(\mathcal V_*) \leq \frac{4\sqrt n}{C_0\mu_\Sigma} \mathbb E P^*(\Sigma^{1/2}g) = \frac4{C_0}\sqrt n. \]

By Lemma \ref{gc:lem:matrix-deviation}, for every $u>0$, with probability at least $1-2e^{-u^2}$,
\begin{align*}
\sup_{v\in \mathcal V_*} \left|\frac{\|Yv\|_2}{\sqrt n}-1\right|
&\leq CK^2\frac{w(\mathcal V_*)+u}{\sqrt n}\\
&\leq CK^2 \left(\frac4{C_0}+\frac u{\sqrt n}\right).
\end{align*}

Consequently, if $u\leq c_0\sqrt n$,
\[ \inf_{v\in \mathcal V_*}\frac{\|Yv\|_2}{\sqrt n} \geq 1-CK^2\left(\frac4{C_0}+c_0\right) \geq\frac12, \]
where the last inequality follows by choosing $C_0$ sufficiently large and $c_0$ sufficiently small that
\[ CK^2\left(\frac4{C_0}+c_0\right)\leq\frac12. \]

Fix $\mathcal{E}\geq0$ and let $\Delta\in\mathcal K_{2\mathcal{E}/\lambda}(\beta^*)$.
The radius argument of Lemma \ref{gc:lem:radius-general} gives
\[P(\Delta)\leq4(P(\beta^*)+\mathcal{E}/\lambda).\]

If $P(\beta^*)+\mathcal{E}/\lambda=0$, then $\Delta=0$ and the conclusion is immediate.
Otherwise, for a nonzero $\Delta$ satisfying
$\|\Delta\|_\Sigma\geq r_{\Sigma,\mathcal{E}}$,
\begin{align*}
P\left(\frac{\Delta}{\|\Delta\|_\Sigma}\right)
&=\frac{P(\Delta)}{\|\Delta\|_\Sigma}\\
&\leq \frac{4(P(\beta^*)+\mathcal{E}/\lambda)}{r_{\Sigma,\mathcal{E}}}\\
&= \frac{4(P(\beta^*)+\mathcal{E}/\lambda)\sqrt n} {C_0(P(\beta^*)+\mathcal{E}/\lambda)\mu_\Sigma}\\
&=\frac{4\sqrt n}{C_0\mu_\Sigma}.
\end{align*}

Thus
\[ v:=\frac{\Sigma^{1/2}\Delta}{\|\Delta\|_\Sigma} \in \mathcal V_*. \]

Since $X=Y\Sigma^{1/2}$,
\[ X\Delta =Y\Sigma^{1/2}\Delta =\|\Delta\|_\Sigma Yv. \]

Therefore, on the event above,
\[ \frac{\|X\Delta\|_2}{\sqrt n} = \|\Delta\|_\Sigma\frac{\|Yv\|_2}{\sqrt n} \geq\frac12\|\Delta\|_\Sigma.\]

Squaring yields
\[ \frac1n\|X\Delta\|_2^2\geq\frac14\|\Delta\|_\Sigma^2, \]
so we may take $c=1/4$. If $\mathcal V_*$ is empty, the inclusion above shows that there are no eligible nonzero displacements, and the assertion holds directly. The defining set $\mathcal V_*$ depends on neither $\lambda$ nor $\mathcal E$, so the conclusion holds simultaneously for all $\mathcal{E}\geq0$.
\end{proof}

\subsection{Estimation and Bregman prediction bounds}
The following basic inequality provides the upper bound used in the proof
of Theorem~\ref{gc:thm:general-bounds}.

\begin{lemma}[Basic inequality and restricted error set]\label{gc:lem:basic-general}
Assume $\Omega_\lambda$ holds.
Then
\begin{equation}\label{gc:eq:basic-general}
\mathcal D_n(\beta^*+\hat\Delta,\beta^*) +\frac\lambda2P(\beta^*+\hat\Delta) \leq\frac\lambda4P(\hat\Delta)+\frac\lambda2P(\beta^*)+\mathcal{E}.
\end{equation}

Consequently, $\hat\Delta\in\mathcal K_{2\mathcal{E}/\lambda}(\beta^*)$, where
\[ \mathcal K_{2\mathcal{E}/\lambda}(\beta^*) :=\left\{\Delta\in\mathbb R^p: P(\beta^*+\Delta)\leq P(\beta^*)+\frac12P(\Delta)+\frac{2\mathcal{E}}{\lambda}\right\}, \]
and
\begin{equation}\label{gc:eq:dev-bound-general}
\mathcal D_n(\beta^*+\hat\Delta,\beta^*)\leq\frac{3\lambda}{4}P(\hat\Delta)+\mathcal{E}.
\end{equation}
\end{lemma}
\begin{proof}
Lemma \ref{gc:lem:objective-transfer} with $\beta=\beta^*$ gives
\[ \mathcal L_n(\beta^*+\hat\Delta)+\frac{\lambda}{2}P(\beta^*+\hat\Delta) \le \mathcal L_n(\beta^*)+\frac{\lambda}{2}P(\beta^*)+\mathcal{E}, \]
which yields
\[ \mathcal D_n(\beta^*+\hat\Delta,\beta^*) + \frac{\lambda}{2}P(\beta^*+\hat\Delta) \le -\left\langle\nabla\mathcal L_n(\beta^*),\hat\Delta\right\rangle + \frac{\lambda}{2}P(\beta^*)+\mathcal{E}. \]

By duality and the event $\Omega_{\lambda}$,
\[ -\left\langle\nabla\mathcal L_n(\beta^*),\hat\Delta\right\rangle \le P^*(\nabla\mathcal L_n(\beta^*))P(\hat\Delta) \le \frac{\lambda}{4}P(\hat\Delta). \]

Therefore
\[ \mathcal D_n(\beta^*+\hat\Delta,\beta^*) + \frac{\lambda}{2}P(\beta^*+\hat\Delta) \le \frac{\lambda}{4}P(\hat\Delta) + \frac{\lambda}{2}P(\beta^*)+\mathcal{E}. \]

Since $\mathcal D_n(\beta^*+\hat\Delta,\beta^*)\ge0$ by convexity,
\[ P(\beta^*+\hat\Delta) \le P(\beta^*)+\frac12P(\hat\Delta)+\frac{2\mathcal{E}}{\lambda}. \]
Thus $\hat\Delta\in\mathcal K_{2\mathcal{E}/\lambda}(\beta^*)$.

Finally, using the triangle inequality,
\[ P(\beta^*)-P(\beta^*+\hat\Delta)\le P(\hat\Delta), \]
so the basic inequality gives
\[ \mathcal D_n(\beta^*+\hat\Delta,\beta^*) \le \frac{\lambda}{4}P(\hat\Delta) + \frac{\lambda}{2}\{P(\beta^*)-P(\beta^*+\hat\Delta)\}+\mathcal{E} \le \frac{3\lambda}{4}P(\hat\Delta)+\mathcal{E}. \]
\end{proof}

\begin{proof}[Proof of Theorem~\ref{gc:thm:general-bounds}]
The basic inequality gives an upper bound at the fitted displacement, but the hypothesis on the loss only applies on an annulus. We first show why that local hypothesis suffices; the last step is a scalar quadratic calculation.
\textbf{Step 1: the basic inequality.}
Lemma~\ref{gc:lem:basic-general} gives $\hat\Delta\in\mathcal K$ and
\begin{equation}\label{gc:eq:proof-bregman-upper}
0\leq D_n(\hat\Delta)
\leq\frac{3\lambda}{4}P(\hat\Delta)+\mathcal E
\leq A\|\hat\Delta\|_\Sigma+\mathcal E.
\end{equation}
The last inequality also holds when $\hat\Delta=0$.
If $\mathcal K=\{0\}$, then $\hat\Delta=0$ and every claimed bound
holds. Henceforth suppose $\mathcal K$ contains a nonzero element.
The compatibility constant is finite because $P$ is a norm on a
finite-dimensional space and $\Sigma$ is positive definite; an explicit
bound is given in Lemma~\ref{gc:lem:explicit}.

\textbf{Step 2: the geometry needed for localization.}
For any $\Delta\in\mathcal K$ and $a\in[0,1]$, convexity and
positive homogeneity of $P$ yield
\begin{align*}
P(\beta^*+a\Delta)
&=P\{(1-a)\beta^*+a(\beta^*+\Delta)\}\\
&\leq(1-a)P(\beta^*)+aP(\beta^*+\Delta)\\
&\leq P(\beta^*)+\tfrac a2P(\Delta)+2a\mathcal E/\lambda\\
&\leq P(\beta^*)+\tfrac12P(a\Delta)+2\mathcal E/\lambda.
\end{align*}
Thus $a\Delta\in\mathcal K$: the set is star-shaped about zero,
even though it need not be a cone. Moreover, subtracting an affine
function from the convex loss preserves convexity, so $D_n$ is convex
as a function of $\Delta$, and $D_n(0)=0$. Consequently,
\begin{equation}\label{gc:eq:bregman-scaling}
D_n(a\Delta)\leq aD_n(\Delta)+(1-a)D_n(0)=aD_n(\Delta).
\end{equation}

\textbf{Step 3: localization at the upper radius.}
This step is required only if $r_0<\infty$.
Suppose $h:=\|\hat\Delta\|_\Sigma\geq r_0$.
Since $r_0>r\geq0$, we have $h>0$ and may set
$a=r_0/h\in(0,1]$, $\widetilde\Delta=a\hat\Delta$.
Step 2 gives $\widetilde\Delta\in\mathcal K$ and
$\|\widetilde\Delta\|_\Sigma=r_0\geq r$. Therefore
\begin{align*}
\kappa r_0^2
&\leq D_n(\widetilde\Delta)
&&\text{by \eqref{gc:eq:unified-curvature}}\\
&\leq aD_n(\hat\Delta)
&&\text{by \eqref{gc:eq:bregman-scaling}}\\
&\leq a(Ah+\mathcal E)
&&\text{by \eqref{gc:eq:proof-bregman-upper}}\\
&=Ar_0+a\mathcal E\\
&\leq Ar_0+\mathcal E<\kappa r_0^2,
\end{align*}
a contradiction. Hence $h<r_0$. No lower bound outside the
local ball has been used. If $r_0=\infty$, every finite error already
satisfies the upper-radius restriction.

\textbf{Step 4: the lower-radius dichotomy and the quadratic bound.}
Write $h=\|\hat\Delta\|_\Sigma$ in either case.

If $h<r$, then $h\leq B_{\mathcal E}$ directly. If $h\geq r$,
Step 3 permits us to apply the lower bound to the actual error, giving
\[
\kappa h^2\leq D_n(\hat\Delta)\leq Ah+\mathcal E.
\]
Thus
\[
\left(h-\frac{A}{2\kappa}\right)^2
\leq\frac{A^2+4\kappa\mathcal E}{4\kappa^2},
\qquad h\leq q_{\mathcal E}.
\]
Both cases imply $h\leq\max\{r,q_{\mathcal E}\}$.
Inserting this bound into \eqref{gc:eq:proof-bregman-upper} proves
the Bregman bound. The eigenvalue inequality
$\|\Delta\|_\Sigma^2\geq\rho_{\min}\|\Delta\|_2^2$
proves the Euclidean bound.

\textbf{Step 5: separating the terms in the rate.}
Since $A,\mathcal E\geq0$,
\[
\sqrt{A^2+4\kappa\mathcal E}
\leq A+2\sqrt{\kappa\mathcal E},
\qquad q_{\mathcal E}\leq\frac A\kappa+
\sqrt{\frac{\mathcal E}{\kappa}}.
\]
Using $\max\{r,q\}\leq r+q$ gives
\eqref{gc:eq:additive-estimation}. Finally,
\[
A B_{\mathcal E}+\mathcal E
\leq Ar+\frac{A^2}{\kappa}
+A\sqrt{\frac{\mathcal E}{\kappa}}+\mathcal E
\leq Ar+\frac{3A^2}{2\kappa}+\frac32\mathcal E,
\]
where the last step uses $2xy\leq x^2+y^2$ with
$x=A/\sqrt\kappa$, $y=\sqrt{\mathcal E}$.
\end{proof}

\begin{proof}[Proof of Corollary~\ref{gc:cor:pure}]
We follow the localization argument of Theorem~\ref{gc:thm:general-bounds}, starting from exact optimality of the exclusive-Lasso estimator.
Set
\[
v:=\hat\beta_{\infty,\lambda}-\beta^*, \qquad h:=\|v\|_\Sigma, \qquad D_n(v):=\mathcal D_n(\beta^*+v,\beta^*).
\]
If $v=0$, both conclusions hold immediately.
Henceforth suppose $v\ne0$.

\textbf{Step 1: exact optimality and the restricted error set.}
Since $\hat\beta_{\infty,\lambda}$ minimizes the limiting objective,
\[
\mathcal L_n(\beta^*+v)+\frac{\lambda}{2}P(\beta^*+v) \leq \mathcal L_n(\beta^*)+\frac{\lambda}{2}P(\beta^*).
\]
Using the definition of $D_n$ and duality on $\Omega_\lambda$, we obtain
\begin{align*}
D_n(v)+\frac{\lambda}{2}P(\beta^*+v)
&\leq -\langle\nabla\mathcal L_n(\beta^*),v\rangle +\frac{\lambda}{2}P(\beta^*)\\
&\leq P^*(\nabla\mathcal L_n(\beta^*))P(v) +\frac{\lambda}{2}P(\beta^*)\\
&\leq
\frac{\lambda}{4}P(v)+\frac{\lambda}{2}P(\beta^*).
\end{align*}
Convexity of the loss implies $D_n(v)\geq0$.
Dropping this term and dividing by $\lambda/2$ gives
\[ P(\beta^*+v)\leq P(\beta^*)+\frac12P(v), \]
which is precisely $v\in\mathcal K_0(\beta^*)$.
Moreover, the triangle inequality gives
\[ P(\beta^*)-P(\beta^*+v)\leq P(v). \]
Consequently, the same basic inequality yields
\begin{align*}
D_n(v)
&\leq \frac{\lambda}{2}\{P(\beta^*)-P(\beta^*+v)\} +\frac{\lambda}{4}P(v)\\
&\leq \frac{3\lambda}{4}P(v)\\
&\leq \frac{3\lambda}{4}\Psi_\Sigma(\mathcal K_0(\beta^*)) \|v\|_\Sigma =A_0 h.
\end{align*}

\textbf{Step 2: localization when $r_0<\infty$.}
Suppose, for a contradiction, that $h\geq r_0$, and set $a=r_0/h\in(0,1]$.
Convexity and homogeneity of $P$ give
\begin{align*}
P(\beta^*+av)
&\leq (1-a)P(\beta^*)+aP(\beta^*+v)\\
&\leq P(\beta^*)+\frac a2P(v)\\
&=P(\beta^*)+\frac12P(av).
\end{align*}
Thus $av\in\mathcal K_0(\beta^*)$, and $\|av\|_\Sigma=r_0$.
As a function of its displacement, $D_n$ is convex and $D_n(0)=0$, so
\[
D_n(av)\leq aD_n(v)+(1-a)D_n(0)=aD_n(v).
\]
Applying the assumed lower bound at $av$, followed by Step 1, gives
\[
\kappa r_0^2 \leq D_n(av) \leq a D_n(v) \leq a A_0 h =A_0 r_0 <\kappa r_0^2.
\]
The strict inequality follows from $A_0<\kappa r_0$.
This contradiction proves $h<r_0$.
If $r_0=\infty$, no localization step is needed.

\textbf{Step 3: estimation and prediction bounds.}
If $h<r$, the estimation bound follows directly.
Otherwise, $r\leq h<r_0$, so the assumed lower bound and Step 1 imply
\[
\kappa h^2\leq D_n(v)\leq A_0h.
\]
Since $h>0$, division by $\kappa h$ gives $h\leq A_0/\kappa$.
Combining the two cases yields
\[
\|\hat\beta_{\infty,\lambda}-\beta^*\|_\Sigma \leq\max\{r,A_0/\kappa\}.
\]
Finally, substituting this bound into $D_n(v)\leq A_0h$ gives
\[
\mathcal D_n(\hat\beta_{\infty,\lambda},\beta^*) \leq A_0\max\{r,A_0/\kappa\}.
\]
\end{proof}

\begin{lemma}[Explicit bounds]\label{gc:lem:explicit}
Let $v_j:=\lambda_{\max}(\Sigma_{C_jC_j})$ and $\lambda_{\min}(\Sigma)\geq\rho_{\min}>0$. 
For every $\lambda>0$ and $\mathcal E\geq0$,
\[ \Psi_\Sigma(\mathcal K_{2\mathcal E/\lambda}(\beta^*)) \leq\sqrt{\frac{C_{\max}}{\rho_{\min}}}, \]
and
\[ \mu_\Sigma \leq \left( \sum_{j=1}^d2v_j\{\log(2|C_j|)+1\} \right)^{1/2}. \]

\end{lemma}
\begin{proof}[Proof of Lemma~\ref{gc:lem:explicit}]
By Cauchy--Schwarz within each group,
\[ \|\Delta_{C_j}\|_1^2 = \left(\sum_{i\in C_j}|\Delta_i|\right)^2 \leq |C_j|\sum_{i\in C_j}\Delta_i^2. \]

Thus
\[ P(\Delta)^2 \leq \sum_j|C_j|\|\Delta_{C_j}\|_2^2 \leq C_{\max}\|\Delta\|_2^2. \]

Also, the eigenvalue assumption gives
\[ \|\Delta\|_\Sigma^2 =\Delta^T\Sigma\Delta \geq\rho_{\min}\|\Delta\|_2^2. \]

For every nonzero $\Delta$, it follows that
\[ \frac{P(\Delta)}{\|\Delta\|_\Sigma} \leq \frac{\sqrt{C_{\max}}\|\Delta\|_2} {\sqrt{\rho_{\min}}\|\Delta\|_2} = \sqrt{\frac{C_{\max}}{\rho_{\min}}}. \]
Taking the supremum over $\mathcal K_{2\mathcal{E}/\lambda}(\beta^*)\setminus\{0\}$ proves the bound on $\Psi_\Sigma$; the case $\mathcal K_{2\mathcal{E}/\lambda}(\beta^*)=\{0\}$ is immediate.

For the Gaussian width bound, let $Z=\Sigma^{1/2}g$.
For $k\in C_j$, $Z_k$ is Gaussian with mean zero and variance $\Sigma_{kk}\leq v_j$. 
Hence, for $a\geq0$,
\[ \mathbb P(|Z_k|>a) \leq2\exp\left(-\frac{a^2}{2v_j}\right). \]

A union bound over $C_j$ gives
\[ \mathbb P(\|Z_{C_j}\|_\infty^2>a) \leq 2|C_j|\exp\left(-\frac a{2v_j}\right),
\qquad a\geq0. \]

Put $a_j=2v_j\log(2|C_j|)$. 
Integrating the tail,
\begin{align*}
\mathbb E\|Z_{C_j}\|_\infty^2
&=\int_0^\infty \mathbb P(\|Z_{C_j}\|_\infty^2>a)\,da\\
&\leq a_j+\int_{a_j}^\infty2|C_j|e^{-a/(2v_j)}\,da\\
&= a_j+4|C_j|v_j e^{-a_j/(2v_j)}\\
&= 2v_j\{\log(2|C_j|)+1\}.
\end{align*}

Finally, Jensen's inequality yields
\begin{align*}
\mu_\Sigma
&= \mathbb E \left(\sum_j\|Z_{C_j}\|_\infty^2\right)^{1/2}\\
&\leq \left(\sum_j\mathbb E\|Z_{C_j}\|_\infty^2\right)^{1/2}\\
&\leq \left(\sum_j2v_j\{\log(2|C_j|)+1\}\right)^{1/2}.
\end{align*}
\end{proof}

\subsection{Proofs of support and representative recovery}
\label{rec:sec:proofs}

\begin{proof}[Proof of Theorem~\ref{rec:thm:support}]
\textbf{Step 1: pass from estimation to coordinate accuracy.}
Theorem~\ref{gc:thm:general-bounds} gives
$\|\hat\beta_{t,\lambda}-\beta^*\|_2\le\delta_{t,\lambda}$.
For any vector $v$, $|v_k|\le(\sum_jv_j^2)^{1/2}$ for every $k$;
therefore
\[
 \max_k|\hat\beta_{t,\lambda,k}-\beta_k^*|
 \le\|\hat\beta_{t,\lambda}-\beta^*\|_2\le\delta_{t,\lambda}.
\]
This is simultaneous coordinate control; no new coordinatewise
probability bound or union bound is needed.

\textbf{Step 2: exclude false positives.}
If $k\notin S$, then $\beta_k^*=0$ and
$|\hat\beta_{t,\lambda,k}|\le\delta_{t,\lambda}\le\tau$.
The strict threshold in \eqref{rec:eq:selectors} sets this coordinate
to zero, including when its magnitude equals $\tau$.
This argument also proves the entire assertion when $S=\varnothing$.

\textbf{Step 3: retain every nonzero coefficient.}
For $k\in S$, the triangle inequality implies
\[
 |\hat\beta_{t,\lambda,k}|
 \ge|\beta_k^*|-|\hat\beta_{t,\lambda,k}-\beta_k^*|
 \ge\beta_{\min}-\delta_{t,\lambda}>\tau.
\]
Thus every true active coordinate is retained. Together with Step 2
this proves $\widehat S_\tau=S$.

\textbf{Step 4: preserve signs.}
The threshold window implies
$\beta_{\min}>\tau+\delta_{t,\lambda}\ge\delta_{t,\lambda}$.
If $\beta_k^*>0$, then
$\hat\beta_{t,\lambda,k}\ge\beta_k^*-\delta_{t,\lambda}>0$.
If $\beta_k^*<0$, then
$\hat\beta_{t,\lambda,k}\le\beta_k^*+\delta_{t,\lambda}<0$.
Thresholding does not alter retained values, proving the signed claim.

\textbf{Step 5: probability and consistency.}
On $\mathcal H$, replacing $\delta_{t,\lambda}$ by the larger
$\bar\delta$ preserves all the preceding inequalities.
Hence the recovery event contains $\mathcal H$ and has probability
at least $1-\alpha$. If
$\bar\delta_n/\beta_{\min,n}\to0$, then eventually
$2\bar\delta_n<\beta_{\min,n}$, so $\tau_n=\bar\delta_n$ is admissible.
The lower probability bound $1-\alpha_n$ tends to one.
For empty targets only the false-positive argument is required.
\end{proof}

\begin{proof}[Proof of Corollary~\ref{rec:cor:groups}]
Work on the event where every coordinate error is at most $e$.
The reverse triangle inequality gives, for each coordinate,
\begin{equation}\label{rec:eq:magnitude-error}
 \big||\hat\beta_{t,\lambda,k}|-|\beta_k^*|\big|\le e.
\end{equation}

\textbf{Step 1: active groups.}
If $g\notin\mathcal G^*$, every target coefficient in $C_g$ is zero.
Thus every fitted magnitude is at most $e\le\tau$ and the group is
excluded. If $g\in\mathcal G^*$, choose a coordinate attaining
$m_g^*$. Its fitted magnitude is at least
$m_g^*-e\ge m_*-e>\tau$, so the group is included.
This proves equality of the group sets, including the empty case.
If $\widehat S_\tau=S$, equality of induced groups also follows
directly from their definitions.

\textbf{Step 2: dominant-coordinate ranking.}
The identity in a singleton active group is immediate.
For every other active group and every $k\ne j_g^*$,
\begin{align*}
 |\hat\beta_{t,\lambda,j_g^*}|-|\hat\beta_{t,\lambda,k}|
 &\ge|\beta_{j_g^*}^*|-|\beta_k^*|-2e\\
 &\ge\Delta_g-2e>0 .
\end{align*}
Hence the fitted group maximum is attained uniquely at $j_g^*$.
Step 1 ensures this ranking is performed in exactly the active groups.

\textbf{Step 3: acceptable representatives.}
If $\mathcal A_g=C_g$, every possible output is acceptable.
Otherwise choose $j\in\mathcal A_g$ maximizing $|\beta_j^*|$ there.
For every $k\in C_g\setminus\mathcal A_g$,
\[
 |\hat\beta_{t,\lambda,j}|-|\hat\beta_{t,\lambda,k}|
 \ge|\beta_j^*|-|\beta_k^*|-2e
 \ge\Gamma_g-2e>0 .
\]
No unacceptable coordinate can maximize the fitted magnitude.
This proves the assertion regardless of ties between acceptable
coordinates.

\textbf{Step 4: one true coordinate in each active group.}
In a nonsingleton active group all competitors have true coefficient
zero, so its unique dominant gap is $\Delta_g=m_g^*$.
The group condition yields $m_g^*>\tau+e\ge2e$.
Step 2 identifies the true coordinate in that group; a singleton
group is automatic. Step 1 excludes inactive groups, so the resulting
representative set is exactly $S$.

\textbf{Step 5: probability and limits.}
On an event with coordinate error at most $\bar\delta$, use
$e=\tau=\bar\delta$. The stated strict signal and gap inequalities
imply the deterministic conditions above. The joint recovery event
therefore has probability at least $1-\alpha$, with no added
failure probability for ranking or group selection.
Each asserted vanishing error-to-gap ratio makes the corresponding
strict inequality hold eventually; combined with $\alpha_n\to0$,
this proves the consistency assertions.
\end{proof}

\section{Supporting results and proofs for the examples}\label{app:examples}
\subsection{Mean squared loss}\label{app:squared}
\begin{lemma}[Bregman divergence for squared loss]\label{sq:lem:divergence}
For every $\Delta\in\mathbb R^p$,
\[
\nabla\mathcal L_n(\beta^*)=-\frac1nX^\top\varepsilon,
\qquad
\mathcal D_n(\beta^*+\Delta,\beta^*)=\frac1{2n}\|X\Delta\|_2^2.
\]
\end{lemma}
\begin{proof}
Differentiation gives $\nabla\mathcal L_n(\beta)=X^\top(X\beta-y)/n$.
Using $y=X\beta^*+\varepsilon$,
\begin{align*}
\mathcal L_n(\beta^*+\Delta)-\mathcal L_n(\beta^*)
&=\frac1{2n}\{\|\varepsilon-X\Delta\|_2^2-\|\varepsilon\|_2^2\}\\
&=\frac1{2n}\|X\Delta\|_2^2-\frac1n\varepsilon^\top X\Delta.
\end{align*}
Subtracting $\langle\nabla\mathcal L_n(\beta^*),\Delta\rangle
=-\varepsilon^\top X\Delta/n$ proves the identity.
\end{proof}

\begin{lemma}[Gradient bound for Gaussian noise]\label{sq:lem:score}
Assume $\varepsilon\mid X\sim N(0,\sigma^2 I_n)$, where $\sigma>0$.
For $0<\eta<1$, set
\[
b_j:=\max_{k\in C_j}\frac{\|X_{\cdot k}\|_2}{\sqrt n},
\]
where $X_{\cdot k}$ is the $k$-th column of $X$.
Conditionally on any design $X$ satisfying
\[
\lambda\geq4\sigma\left\{
\sum_{j=1}^d\frac{2b_j^2}{n}\log\frac{2d|C_j|}{\eta}
\right\}^{1/2},
\]
the event $\Omega_\lambda$ holds with probability at least $1-\eta$.
\end{lemma}
\begin{proof}
For a nonzero column,
\[
\frac1nX_{\cdot k}^\top\varepsilon\mid X
\sim N\left(0,\frac{\sigma^2\|X_{\cdot k}\|_2^2}{n^2}\right).
\]
The Gaussian tail bound gives, for $k\in C_j$,
\[
\mathbb P\left(\left|\frac1nX_{\cdot k}^\top\varepsilon\right|>a
\,\middle|\,X\right)
\leq2\exp\left(-\frac{na^2}{2\sigma^2b_j^2}\right).
\]
Taking $a_j=\sigma b_j\sqrt{2\log(2d|C_j|/\eta)/n}$ makes this
probability at most $\eta/(d|C_j|)$. Zero columns contribute zero.
A union bound over all groups and coordinates therefore yields,
with conditional probability at least $1-\eta$,
\begin{align*}
P^*(\nabla\mathcal L_n(\beta^*))
&=\left\{\sum_j\left\|\frac1nX_{C_j}^\top\varepsilon\right\|_\infty^2\right\}^{1/2}\\
&\leq\left(\sum_j a_j^2\right)^{1/2}
=\sigma\left\{\sum_j\frac{2b_j^2}{n}\log\frac{2d|C_j|}{\eta}\right\}^{1/2}
\leq\frac\lambda4.
\end{align*}
\end{proof}

\begin{proof}[Proof of Theorem~\ref{sq:cor:bounds}]
Lemma~\ref{sq:lem:divergence} and Theorem~\ref{gc:thm:rsc-general} give
\[
\mathcal D_n(\beta^*+\Delta,\beta^*)
=\frac1{2n}\|X\Delta\|_2^2\geq\frac c2\|\Delta\|_\Sigma^2
\]
for all eligible displacements. Apply Theorem~\ref{gc:thm:general-bounds}
with $r=r_{\Sigma,\mathcal E}$, $r_0=\infty$, and
$\kappa=c/2$. No localization condition is needed. The prediction bound follows by multiplying its
Bregman bound by two, and the Euclidean bound follows from
$\|\Delta\|_2\leq\|\Delta\|_\Sigma/\sqrt{\rho_{\min}}$.
Finally, conditional Gaussian score failure has probability at most
$\eta$ on each eligible design. Taking expectations and adding the
design-event failure probability $2e^{-u^2}$ proves the stated
probability bound.
\end{proof}

\paragraph{Explicit squared-loss recovery bounds}
Assume the design hypotheses of Theorem~\ref{gc:thm:rsc-general},
$\lambda_{\min}(\Sigma)\geq\rho_{\min}>0$, and
$\varepsilon\mid X\sim N(0,\sigma^2I_n)$.
For squared loss, optimality relative to zero and nonnegativity
of the loss give
\[
P_t(\hat\beta_{t,\lambda})\le\frac{\|y\|_2^2}{n\lambda},
\qquad
P(\hat\beta_{\infty,\lambda})\le\frac{\|y\|_2^2}{n\lambda}.
\]
Together with \eqref{rec:eq:penalty-coercivity}, this proves
\begin{equation}\label{rec:eq:squared-allowance}
\mathcal E\le\frac{a_t}{\lambda}
(\sqrt{C_{\max}}+1)\frac{\|y\|_2^2}{n}.
\end{equation}
Recall $M_y$, $V_{y,n}$ and
$\overline{\mathcal E}^{\,\mathrm{sq}}_t$ from
\eqref{rec:eq:response-envelope}.
The bound $\|y\|_2^2/n\leq V_{y,n}$ holds with probability at least
$1-\delta_y$. Indeed, the design and conditional Gaussian-noise
assumptions give
\[
\mathbb P\{|X_i^\top\beta^*|>
KM_y\sqrt{\log(4n/\delta_y)}\}\leq\frac{\delta_y}{2n},
\qquad
\mathbb P\{|\varepsilon_i|>
\sigma\sqrt{2\log(4n/\delta_y)}\}\leq\frac{\delta_y}{2n}.
\]
When $M_y=0$, the signal is zero almost surely. A union bound gives
$\max_i|y_i|\leq(KM_y+\sqrt2\sigma)\sqrt{\log(4n/\delta_y)}$,
which implies the asserted bound.

\begin{proof}[Proof of Corollary~\ref{rec:cor:squared}]
Let $\mathcal D_X$ be the stipulated design event. Conditional on
each $X\in\mathcal D_X$, Lemma~\ref{sq:lem:score} bounds score failure
by $\eta$. Taking expectations gives
$\mathbb P(\Omega_\lambda^c\cap\mathcal D_X)\le\eta$.
The localized design event has failure at most $2e^{-u^2}$.
The response bound established above has failure at most
$\delta_y$. Hence the intersection of these three events with
$\mathcal D_X$ has probability at least
$1-\eta-\delta_X-\delta_y-2e^{-u^2}$; independence is not required.

On this intersection,
$\mathcal E\le\overline{\mathcal E}^{\,\mathrm{sq}}_t$,
$A\le\bar A$ by Lemma~\ref{gc:lem:explicit}, and
$r_{\Sigma,\mathcal E}\le\bar r^{\,\mathrm{sq}}_t$.
The quadratic-root bound is nondecreasing in both nonnegative
arguments $A,\mathcal E$. Theorem~\ref{sq:cor:bounds} therefore gives
$\|\hat\beta_{t,\lambda}-\beta^*\|_2
\le\bar\delta^{\,\mathrm{sq}}_t$.
The infinity-norm bound follows because
$\|\cdot\|_\infty\le\|\cdot\|_2$.
Apply Theorem~\ref{rec:thm:support} and
Corollary~\ref{rec:cor:groups} with this common error bound and
threshold. These are deterministic implications on the intersection,
so none adds a failure probability.
If $\mathcal E=0$ identically, discard the response-envelope event
from the intersection and its failure probability from the bound.
\end{proof}

\subsubsection{Proofs for the exclusive-Lasso comparison}
\label{app:exclusive-rate-comparison}

\begin{proof}[Proof of Lemma~\ref{cmp:lem:balanced-geometry}]
Put $R=P(\beta^*)$.
For two groups,
\[
 \frac{\|v\|_1}{\sqrt2}\leq P(v)\leq\|v\|_1,
 \qquad v\in\mathbb R^p.
\]
The assumption on the groupwise signal magnitudes gives
\[
 \|\beta^*\|_1=\sqrt2R.
\]

Fix $\Delta\in\mathcal K_0(\beta^*)$ and write
\[
 a=\|\Delta_S\|_1,\qquad
 b=\|\Delta_{S^c}\|_1.
\]
Since $\beta^*_{S^c}=0$, the reverse triangle inequality
on the active coordinates gives
\[
 \|\beta^*+\Delta\|_1
 =
 \|\beta^*_S+\Delta_S\|_1+\|\Delta_{S^c}\|_1
 \geq \sqrt2R-a+b.
\]
Combining this with the defining inequality for
$\mathcal K_0(\beta^*)$ yields
\[
 R+\frac{b-a}{\sqrt2}
 \leq P(\beta^*+\Delta)
 \leq R+\frac12P(\Delta)
 \leq R+\frac{a+b}{2}.
\]
After cancellation,
\[
 (\sqrt2-1)b\leq(\sqrt2+1)a,
\]
which is \eqref{cmp:eq:balanced-cone}.
It follows that
\[
 P(\Delta)
 \leq a+b
 \leq(4+2\sqrt2)a
 \leq(4+2\sqrt2)\sqrt s\,\|\Delta\|_2.
\]
Taking the supremum over nonzero
$\Delta\in\mathcal K_0(\beta^*)$ proves the compatibility
bound.
\end{proof}

\begin{proof}[Proof of Proposition~\ref{cmp:prop:exclusive-rates}]
Write
\[
 \ell_\eta:=\log(2p/\eta),\qquad
 \hat\Delta:=\hat\beta_{\infty,\lambda}-\beta^*.
\]

The design rows are isotropic. Moreover, for
$v\in\mathbb R^p$ and $z\in\mathbb R$,
\[
 \mathbb E e^{zX_i^\top v}
 =
 \prod_{k=1}^p\cosh(zv_k)
 \leq
 \exp\!\left(\frac{z^2\|v\|_2^2}{2}\right).
\]
Thus the directional sub-Gaussian constant in
Theorem~\ref{gc:thm:rsc-general} is bounded by a universal
constant, independently of $p$. In particular, the constants
$c,C_0,c_0$ in that theorem can be chosen universally.

We next bound the Gaussian complexity.
Here $\Sigma=I_p$, so the quantities $v_j$ in
Lemma~\ref{gc:lem:explicit} equal one. Applying its
Gaussian-complexity bound with two groups of size $m$ gives
\[
 \mu_{I_p}^2
 \leq4\{\log(2m)+1\}
 \leq C_\mu^2\log(2p)
\]
for a universal constant $C_\mu$.

Every column of $X$ has Euclidean norm $\sqrt n$.
Consequently, $b_1=b_2=1$, and the score threshold becomes
\[
 4\sigma
 \left\{
 \sum_{j=1}^2\frac{2}{n}
       \log\frac{4m}{\eta}
 \right\}^{1/2}
 =
 8\sigma\sqrt{\frac{\ell_\eta}{n}}
 =
 \lambda.
\]
Lemma~\ref{sq:lem:score} therefore gives
\[
 \mathbb P(\Omega_\lambda^c\mid X)\leq\eta
\]
for every realization of $X$, and hence
$\mathbb P(\Omega_\lambda^c)\leq\eta$.

Take $u=c_0\sqrt n$ in
Theorem~\ref{gc:thm:rsc-general}, and denote the resulting
design event by $\mathcal A$.
Then
\[
 \mathbb P(\mathcal A^c)\leq2e^{-c_0^2n}.
\]
On $\mathcal A$, the squared-loss identity gives
\[
 \mathcal D_n(\beta^*+\Delta,\beta^*)
 =
 \frac1{2n}\|X\Delta\|_2^2
 \geq\kappa\|\Delta\|_2^2,
 \qquad \kappa:=c/2,
\]
simultaneously for
$\Delta\in\mathcal K_0(\beta^*)$ satisfying
$\|\Delta\|_2\geq r$, where
\[
 r:=C_0\frac{R\mu_{I_p}}{\sqrt n}.
\]
There is no upper-radius restriction for squared loss.

By the Gaussian-complexity bound above and
Lemma~\ref{cmp:lem:balanced-geometry},
\begin{align*}
 r
 &\leq C_rR\sqrt{\frac{\ell_\eta}{n}},\\
 A_0
 &:=
 \frac{3\lambda}{4}
 \Psi_{I_p}\bigl(\mathcal K_0(\beta^*)\bigr)\\
 &\leq
 \frac{3\lambda}{4}(4+2\sqrt2)\sqrt s
 \leq C_A\sigma
       \sqrt{\frac{s\ell_\eta}{n}},
\end{align*}
where $C_r,C_A$ are universal.

On $\mathcal A\cap\Omega_\lambda$, apply
Corollary~\ref{gc:cor:pure} with $r_0=\infty$.
Writing
\[
 B_0:=\max\{r,A_0/\kappa\},
\]
we obtain
\[
 \|\hat\Delta\|_2\leq B_0,
 \qquad
 \mathcal D_n(\hat\beta_{\infty,\lambda},\beta^*)
 \leq A_0B_0.
\]
The estimation bound follows from
\begin{align*}
 \|\hat\Delta\|_2^2
 &\leq B_0^2\\
 &\leq r^2+\frac{A_0^2}{\kappa^2}\\
 &\leq
 C(R^2+\sigma^2s)\frac{\ell_\eta}{n}.
\end{align*}

For empirical prediction, the squared-loss divergence identity
and $B_0\leq r+A_0/\kappa$ give
\begin{align*}
 \frac1n\|X\hat\Delta\|_2^2
 &\leq2A_0B_0\\
 &\leq2A_0r+\frac{2A_0^2}{\kappa}\\
 &\leq
 C\{\sigma R\sqrt s+\sigma^2s\}
       \frac{\ell_\eta}{n}\\
 &\leq
 C'(R^2+\sigma^2s)\frac{\ell_\eta}{n}.
\end{align*}
The last step uses
$2\sigma R\sqrt s\leq R^2+\sigma^2s$.
Enlarging the universal constant proves
\eqref{eq:exclusive-rate-comparison} on
$\mathcal A\cap\Omega_\lambda$.
A union bound gives
\[
 \mathbb P(\mathcal A\cap\Omega_\lambda)
 \geq1-\eta-2e^{-c_0^2n},
\]
so we may take $c_*=c_0^2$.

Finally, $X_0$ is independent of the training data and
$\mathbb E[X_0X_0^\top]=I_p$. Therefore,
\[
 \mathbb E\!\left[
 (X_0^\top\hat\Delta)^2
 \,\middle|\,X,y
 \right]
 =
 \hat\Delta^\top\mathbb E[X_0X_0^\top]\hat\Delta
 =
 \|\hat\Delta\|_2^2,
\]
which proves the population prediction assertion.
\end{proof}

\subsection{Logistic regression}\label{app:logistic}
\begin{lemma}[A local lower bound for logistic loss under sub-Gaussian designs]
\label{gc:lem:logistic-lower}
Assume the design hypotheses of Theorem~\ref{gc:thm:rsc-general}, with
$K\geq1$ under the stated Orlicz-norm convention. Fix a deterministic
$\beta^*$ satisfying $\|\beta^*\|_\Sigma\leq M<\infty$, and fix
$r_0>0$. Let
\begin{align}
U&:=2K\sqrt{2\log(16K^2)},\qquad
T:=KM\sqrt{2\log(8\sqrt2 K^2)},\label{gc:eq:truncation-constants}\\
C_{\mathrm{log}}&:=256 C_{\mathrm{cmp}}KU,\qquad
c_{\mathrm{log}}:=\frac1{2U^4},\qquad
\kappa_{\mathrm{log}}:=\frac{\omega(T+r_0U)}8,
\label{gc:eq:logistic-constants}
\end{align}
where $\omega(a):=\sigma(a)\{1-\sigma(a)\}=(2+e^a+e^{-a})^{-1}$
and $C_{\mathrm{cmp}}\geq1$ is the universal sub-Gaussian comparison
constant specified in the Gaussian comparison step of the proof. For $\mathcal E\geq0$, put
\[
\widetilde r_{\Sigma,\mathcal E}
:=C_{\mathrm{log}}
\frac{\{P(\beta^*)+\mathcal E/\lambda\}\mu_\Sigma}{\sqrt n}.
\]
There is a design event $\mathcal A_{\mathrm{log}}$ with
\[
\mathbb P(\mathcal A_{\mathrm{log}})
\geq1-\exp(-c_{\mathrm{log}}n)
\]
on which
\begin{equation}\label{gc:eq:logistic-local-rsc}
\mathcal D_n(\beta^*+\Delta,\beta^*)
\geq\kappa_{\mathrm{log}}\|\Delta\|_\Sigma^2
\end{equation}
simultaneously for every $\mathcal E\geq0$, every $\lambda>0$, and
every $\Delta\in\mathcal K_{2\mathcal E/\lambda}(\beta^*)$ satisfying
$\widetilde r_{\Sigma,\mathcal E}\leq\|\Delta\|_\Sigma\leq r_0$.
The graph, $\Sigma$, the target, and the row distributions are fixed
when this event is constructed. Uniformity over all targets in the
$\Sigma$-ball, or over graphs chosen from the same observations, is
not asserted. The response distribution is not needed for this lemma.
\end{lemma}

\begin{proof}
A minimum-weight argument can be ineffective because
$\min_i\omega(X_i^\top\beta)$ can be very small under an unbounded
design even when an average weighted quadratic form has useful
quadratic growth. This limitation is discussed by
\citet[Section~3]{Bach2010}. We instead retain rows with
moderate target logits and moderate directional projections. The
random-design truncation argument is related to
\citet{Negahban2010}, who study restricted lower bounds for generalized linear models.
We provide the argument for the exclusive norm, including the event
that is simultaneous in the approximation allowance.

\textbf{Step 1: integral representation of the loss increment.}
Put $b(a)=\log(1+e^a)$. Direct differentiation gives
$b'(a)=\sigma(a)$ and $b''(a)=\omega(a)$.
For $\eta_i=X_i^\top\beta^*$ and $v_i=X_i^\top\Delta$,
the linear response term cancels from the Bregman divergence:
\[
D_n(\Delta)=\frac1n\sum_i
\{b(\eta_i+v_i)-b(\eta_i)-b'(\eta_i)v_i\}.
\]
For $g_i(s)=b(\eta_i+sv_i)$, the fundamental theorem of calculus,
applied twice, gives
\begin{align*}
g_i(1)-g_i(0)-g_i'(0)
&=\int_0^1\{g_i'(s)-g_i'(0)\}\,ds\\
&=\int_0^1\int_0^s g_i''(a)\,da\,ds
=\int_0^1(1-a)g_i''(a)\,da.
\end{align*}
Since $g_i''(a)=v_i^2\omega(\eta_i+av_i)$, this proves
\begin{equation}\label{gc:eq:logistic-integral}
D_n(\Delta)=\frac1n\sum_i v_i^2
\int_0^1(1-a)\omega(\eta_i+av_i)\,da.
\end{equation}
In particular all summands are nonnegative. The function $\omega$
is even and decreases on $[0,\infty)$, as its denominator
$2+2\cosh(a)$ increases there.

\textbf{Step 2: bounded truncation and explicit population bounds.}
For $\|u\|_\Sigma=1$, let $z_i=X_i^\top u$.
Then $\mathbb Ez_i^2=1$, $\|z_i\|_{\psi_2}\leq K$, and
$\|\eta_i\|_{\psi_2}\leq KM$. Markov's inequality implies
\[
\mathbb P(|z_i|>a)\leq2e^{-a^2/K^2},\qquad a\geq0.
\]
For $M>0$, likewise
$\mathbb P(|\eta_i|>a)\leq2e^{-a^2/(K^2M^2)}$.
When $M=0$, positive definiteness gives $\beta^*=0$, so
$\eta_i=0$ and we take $T=0$.

For any $a\geq0$, tail integration yields
\begin{align}
\mathbb E[z_i^2\mathbf1_{\{|z_i|>a\}}]
&=a^2\mathbb P(|z_i|>a)
+\int_a^\infty 2s\mathbb P(|z_i|>s)\,ds\notag\\
&\leq2(a^2+K^2)e^{-a^2/K^2}.
\label{gc:eq:truncated-second-moment}
\end{align}
Put $b=U^2/(4K^2)=2\log(16K^2)$. Since
$(b+1)e^{-b/2}\leq2$ for $b\geq0$ (its maximum is
$2e^{-1/2}<2$), \eqref{gc:eq:truncated-second-moment} gives
\[
\mathbb E[z_i^2\mathbf1_{\{|z_i|>U/2\}}]
\leq2K^2(b+1)e^{-b}
\leq4K^2e^{-b/2}=\frac14.
\]
Similarly,
\[
\mathbb Ez_i^4
=\int_0^\infty4s^3\mathbb P(|z_i|>s)\,ds
\leq8\int_0^\infty s^3e^{-s^2/K^2}\,ds=4K^4.
\]
Cauchy--Schwarz therefore gives, for $M>0$,
\begin{align*}
\mathbb E[z_i^2\mathbf1_{\{|\eta_i|>T\}}]
&\leq(\mathbb Ez_i^4)^{1/2}
\mathbb P(|\eta_i|>T)^{1/2}\\
&\leq2\sqrt2 K^2e^{-T^2/(2K^2M^2)}=\frac14.
\end{align*}
For $M=0$ this quantity is zero. No independence between $z_i$
and $\eta_i$ has been assumed.

Define
\[
q_U(z)=\begin{cases}
z^2,& |z|\leq U/2,\\
(U-|z|)^2,& U/2<|z|\leq U,\\
0,& |z|>U,
\end{cases}
\qquad
f_u(x)=q_U(x^\top u)\mathbf1_{\{|x^\top\beta^*|\leq T\}}.
\]
The pieces match at $|z|=U/2,U$; their derivatives have absolute
value at most $U$ wherever they exist. Hence $q_U$ is globally
$U$-Lipschitz, $q_U(0)=0$, and
\[
0\leq q_U(z)\leq U^2/4,\qquad
z^2\mathbf1_{\{|z|\leq U/2\}}\leq q_U(z)
\leq z^2\mathbf1_{\{|z|\leq U\}}.
\]
Consequently,
\begin{align}
\mathbb Ef_u(X_i)
&\geq\mathbb E[z_i^2
\mathbf1_{\{|z_i|\leq U/2,\ |\eta_i|\leq T\}}]\notag\\
&\geq\mathbb Ez_i^2
-\mathbb E[z_i^2\mathbf1_{\{|z_i|>U/2\}}]
-\mathbb E[z_i^2\mathbf1_{\{|\eta_i|>T\}}]\notag\\
&\geq1-\frac14-\frac14=\frac12.
\label{gc:eq:logistic-pop-trunc}
\end{align}
This bound holds for each row distribution and every unit direction.
Truncation is used only in the proof; the fitted loss is unchanged.

\textbf{Step 3: one deterministic set of directions for all allowances.}
Let
\[
\mathcal U_n=\left\{u:\|u\|_\Sigma=1,\quad
P(u)\leq\frac{4\sqrt n}{C_{\mathrm{log}}\mu_\Sigma}\right\},
\qquad\mathcal V_n=\Sigma^{1/2}\mathcal U_n.
\]
Because $\Sigma\succ0$ and $P$ is a norm, $\mu_\Sigma>0$.
Both sets are compact and symmetric; $\mathcal V_n\subset S^{p-1}$.
For a nonzero eligible $\Delta$, write $h=\|\Delta\|_\Sigma$,
$u=\Delta/h$. Lemma~\ref{gc:lem:radius-general} implies
\[
P(u)\leq\frac{4\{P(\beta^*)+\mathcal E/\lambda\}}{h}
\leq\frac{4\{P(\beta^*)+\mathcal E/\lambda\}}
{\widetilde r_{\Sigma,\mathcal E}}
=\frac{4\sqrt n}{C_{\mathrm{log}}\mu_\Sigma}.
\]
The cancellation is valid when $P(\beta^*)+\mathcal E/\lambda>0$.
If that sum is zero, the radius lemma forces $\Delta=0$ and the
claim is immediate. Thus every eligible nonzero direction belongs
to $\mathcal U_n$. If $\mathcal U_n$ is empty there are no such
directions, and the lemma holds with probability one. Henceforth
assume it is nonempty. Duality gives
\begin{align}
w(\mathcal V_n)
&=\mathbb E\sup_{u\in\mathcal U_n}
\langle\Sigma^{1/2}g,u\rangle\notag\\
&\leq\frac{4\sqrt n}{C_{\mathrm{log}}\mu_\Sigma}
\mathbb EP^*(\Sigma^{1/2}g)
=\frac{4\sqrt n}{C_{\mathrm{log}}}.
\label{gc:eq:logistic-width}
\end{align}
In particular this indexing set does not involve $\mathcal E$ or
$\lambda$. 

\textbf{Step 4: measurability and symmetrization.}
Set
\[
Z_n=\sup_{u\in\mathcal U_n}
\left|\frac1n\sum_i\{f_u(X_i)-\mathbb Ef_u(X_i)\}\right|.
\]
For each fixed $x$, the map $u\mapsto f_u(x)$ is continuous: the
indicator depends on the fixed target, not on $u$.
Bounded convergence shows that $u\mapsto\mathbb Ef_u(X_i)$
is continuous as well. Suprema can therefore be taken over a
fixed countable dense subset of the compact set $\mathcal U_n$;
all random suprema below are measurable.
Let $X_i'$ be independent copies of the individual rows and let
$\varepsilon_i$ be independent symmetric signs, independent of both
samples. Conditional Jensen's inequality, symmetry under exchange
of each pair $(X_i,X_i')$, and the triangle inequality give
\begin{align}
\mathbb EZ_n
&\leq\frac1n\mathbb E\sup_u
\left|\sum_i\{f_u(X_i)-f_u(X_i')\}\right|\notag\\
&=\frac1n\mathbb E\sup_u
\left|\sum_i\varepsilon_i\{f_u(X_i)-f_u(X_i')\}\right|\notag\\
&\leq\frac2n\mathbb E\sup_u
\left|\sum_i\varepsilon_i f_u(X_i)\right|.
\label{gc:eq:logistic-symmetrization}
\end{align}
For i.i.d. observations, see \citet[Lemma~7.4]{vanHandel2016}. The independent-copy argument above applies to the present independent, not necessarily identically distributed rows.

\textbf{Step 5: conditional contraction}
Condition on the rows and put
$m_i=\mathbf1_{\{|X_i^\top\beta^*|\leq T\}}$ and
$\phi_i(z)=m_iq_U(z)$. The functions $\phi_i$ are now deterministic,
vanish at zero, and are $U$-Lipschitz. Adjoin $0$ to the index set,
writing $\mathcal U_n^0=\mathcal U_n\cup\{0\}$.
The coordinate contraction inequality
\citep[Problem~7.4(b)--(c)]{vanHandel2016} states that
\[
\mathbb E_\varepsilon\sup_{t\in\mathcal T}
\sum_i\varepsilon_i\phi_i(t_i)
\leq U\mathbb E_\varepsilon\sup_{t\in\mathcal T}
\sum_i\varepsilon_it_i.
\]
For completeness, the single-coordinate step follows from
\begin{align*}
\mathbb E_\varepsilon\sup_t\{a_t+\varepsilon\phi(t_j)\}
&=\tfrac12\sup_{s,t}
\{a_s+a_t+\phi(s_j)-\phi(t_j)\}\\
&\leq\tfrac12\sup_{s,t}\{a_s+a_t+U|s_j-t_j|\}\\
&=\tfrac12\sup_{s,t}\{a_s+a_t+U(s_j-t_j)\}\\
&=\mathbb E_\varepsilon\sup_t\{a_t+\varepsilon U t_j\}.
\end{align*}
The passage from the absolute to the signed difference holds because exchanging $s,t$ reverses the sign
of $s_j-t_j$ without changing $a_s+a_t$. Apply this step successively
to all coordinates, conditioning on the remaining signs each time.
This proves the stated inequality. Finite subsets suffice initially;
continuity and monotone limits give it on the compact indexing set.

To handle absolute values, the presence of zero makes both signed
suprema nonnegative. For $S_u=\sum_i\varepsilon_i\phi_i(X_i^\top u)$,
\[
\sup_u|S_u|\leq\sup_u S_u+\sup_u(-S_u),
\qquad\mathbb E_\varepsilon\sup_u(-S_u)
=\mathbb E_\varepsilon\sup_u S_u.
\]
Contracting each one-sided supremum and using symmetry of
$\mathcal U_n$ for the linear process therefore gives
\[
\mathbb E_\varepsilon\sup_{u\in\mathcal U_n}
\left|\sum_i\varepsilon_i f_u(X_i)\right|
\leq2U\mathbb E_\varepsilon\sup_{u\in\mathcal U_n}
\left|\sum_i\varepsilon_iX_i^\top u\right|.
\]
Consequently, with $S_n=n^{-1/2}\sum_i\varepsilon_iX_i$,
\begin{equation}\label{gc:eq:logistic-contraction}
\mathbb EZ_n\leq\frac{4U}{\sqrt n}
\mathbb E\sup_{u\in\mathcal U_n}|\langle S_n,u\rangle|.
\end{equation}

\textbf{Step 6: a sub-Gaussian increment bound}
For $h=u-v$, the variable $\xi_i=\varepsilon_iX_i^\top h$ is
symmetric, centered, and satisfies
$\|\xi_i\|_{\psi_2}\leq K\|h\|_\Sigma=:a$.
For $a=0$ it is identically zero. For $a>0$, tail integration gives
\[
\mathbb E\xi_i^{2m}\leq
4m\int_0^\infty t^{2m-1}e^{-t^2/a^2}\,dt
=2m!a^{2m},\qquad m\geq1.
\]
By symmetry, the exponential moment equals the expectation of the
hyperbolic cosine. Expanding its nonnegative series and using
$(2m)!\geq(m!)^2$ yields, for every real $\theta$,
\begin{align*}
\mathbb E e^{\theta\xi_i}
&=1+\sum_{m\geq1}\frac{\theta^{2m}\mathbb E\xi_i^{2m}}{(2m)!}\\
&\leq1+2\sum_{m\geq1}\frac{(a^2\theta^2)^m}{m!}
=2e^{a^2\theta^2}-1\leq e^{2a^2\theta^2}.
\end{align*}
The last inequality is $(e^x-1)^2\geq0$ with $x=a^2\theta^2$.
Independence across rows and signs now implies
\begin{equation}\label{gc:eq:logistic-increment-mgf}
\mathbb E\exp\{\theta\langle S_n,u-v\rangle\}
=\prod_i\mathbb E e^{\theta\xi_i/\sqrt n}
\leq\exp\{2K^2\theta^2\|u-v\|_\Sigma^2\}.
\end{equation}
Thus the centered process $W_u=\langle S_n,u\rangle$ has
sub-Gaussian increments with metric
$d(u,v)=2K\|u-v\|_\Sigma$: its increment moment-generating function
is at most $\exp\{\theta^2d(u,v)^2/2\}$.
No independence between coordinates of a row is required.

\textbf{Step 7: comparison with the Gaussian process.}
We use the following standard consequence of generic chaining and
Talagrand's majorizing-measure theorem. If $W_u$ is a centered,
separable process with increment moment-generating functions bounded
by $\exp\{\theta^2d(u,v)^2/2\}$, and $G_u$ is a centered separable
Gaussian process with canonical metric
$(\mathbb E(G_u-G_v)^2)^{1/2}=d(u,v)$, then
\begin{equation}\label{gc:eq:subgaussian-comparison}
\mathbb E\sup_u W_u\leq C_{\mathrm{cmp}}\mathbb E\sup_u G_u.
\end{equation}
This is \citet[Corollary~6.26]{vanHandel2016}; its two
inputs are the generic-chaining upper bound (Theorem~6.24) and
the Gaussian majorizing-measure lower bound (Theorem~6.21) there.
 For a formulation via admissible nets see also \citet[Theorem~3.2]{Dirksen2015}. We absorb the universal constants in these comparison inequalities into $C_{\mathrm{cmp}}\geq1$.

Here the index set is $\mathcal U_n^0$, $W_0=0$, and the comparison
process is explicitly
\[
G_u=2K\langle g,\Sigma^{1/2}u\rangle,
\qquad g\sim N(0,I_p).
\]
It is centered and has canonical metric $2K\|u-v\|_\Sigma$.
Both processes have continuous paths on the compact index set, hence
are separable. Symmetry gives $\sup_u|W_u|=\sup_u W_u$;
adjoining zero does not change this supremum. The same facts hold
for $G_u$. Substitution into \eqref{gc:eq:subgaussian-comparison}
therefore gives, 
\begin{equation}\label{gc:eq:linear-process-width}
\mathbb E\sup_{u\in\mathcal U_n}|\langle S_n,u\rangle|
\leq2C_{\mathrm{cmp}}K
\mathbb E\sup_{u\in\mathcal U_n}\langle g,\Sigma^{1/2}u\rangle
=2C_{\mathrm{cmp}}K w(\mathcal V_n).
\end{equation}
Combining \eqref{gc:eq:logistic-width},
\eqref{gc:eq:logistic-contraction}, and
\eqref{gc:eq:linear-process-width}, we obtain
\[
\mathbb EZ_n\leq\frac{8C_{\mathrm{cmp}}KU}{\sqrt n}
 w(\mathcal V_n)
\leq\frac{32C_{\mathrm{cmp}}KU}{C_{\mathrm{log}}}
=\frac18.
\]
The comparison constant is universal; the dependence of the resulting radius on the design distribution is explicit through $K$ and $\mu_\Sigma$.

\textbf{Step 8: concentration about the expected supremum.}
For two samples differing only in row $i$, the reverse triangle
inequality for absolute values and for suprema gives
\[
|Z_n(x_1,\ldots,x_i,\ldots,x_n)
-Z_n(x_1,\ldots,x_i',\ldots,x_n)|
\leq\frac1n\sup_u|f_u(x_i)-f_u(x_i')|
\leq\frac{U^2}{4n}=:c_i.
\]
Here the centering expectations are deterministic, and
$0\leq f_u\leq U^2/4$ for every $u$ and every row value.
McDiarmid's bounded-differences inequality \citep{McDiarmid1989}, in the form of \citet[Theorem~3.11]{vanHandel2016}, gives
\begin{equation}\label{gc:eq:logistic-bounded-differences}
\mathbb P(Z_n-\mathbb EZ_n>s)
\leq\exp\left\{-\frac{2s^2}{\sum_i c_i^2}\right\}
=\exp\{-32ns^2/U^4\}.
\end{equation}
Taking $s=1/8$, we obtain
\[
\mathbb P(Z_n>1/4)\leq e^{-n/(2U^4)}.
\]
Define $\mathcal A_{\mathrm{log}}=\{Z_n\leq1/4\}$.
On this event, Step 2 implies, simultaneously for $u\in\mathcal U_n$,
\begin{equation}\label{gc:eq:logistic-emp-trunc}
\frac1n\sum_i f_u(X_i)
\geq\frac1n\sum_i\mathbb Ef_u(X_i)-Z_n
\geq\frac12-\frac14=\frac14.
\end{equation}

\textbf{Step 9: lower bound on every eligible displacement.}
Fix any $\mathcal E\geq0$, $\lambda>0$, and eligible nonzero
$\Delta=hu$. Step 3 gives $u\in\mathcal U_n$, and $h\leq r_0$.
On a retained row, $|\eta_i|\leq T$ and $|z_i|\leq U$, so for
all $a\in[0,1]$,
\[
|\eta_i+ahz_i|\leq T+r_0U,
\qquad\omega(\eta_i+ahz_i)\geq\omega(T+r_0U).
\]
Discarding the nonnegative contributions of other rows in
\eqref{gc:eq:logistic-integral} and using
$\int_0^1(1-a)\,da=1/2$ now gives
\begin{align*}
D_n(\Delta)
&\geq\frac{h^2\omega(T+r_0U)}{2n}
\sum_i z_i^2\mathbf1_{\{|\eta_i|\leq T,\ |z_i|\leq U\}}\\
&\geq\frac{h^2\omega(T+r_0U)}{2n}\sum_i f_u(X_i)\\
&\geq\frac{\omega(T+r_0U)}8h^2
=\kappa_{\mathrm{log}}\|\Delta\|_\Sigma^2.
\end{align*}
The zero displacement satisfies the same inequality with equality.
The event was constructed without choosing $\mathcal E$ or $\lambda$;
this proves the simultaneous assertion, including its application to
the estimator-dependent heat-flow allowance.
\end{proof}

\begin{lemma}[Gradient bound for logistic regression]
\label{gc:lem:logistic-score}
Assume that, conditionally on $X$, the responses are independent and
\[ y_i\mid X \sim \operatorname{Bernoulli}\bigl(\sigma(X_i^\top\beta^*)\bigr). \]
For $0<\eta<1$, define
\[ b_j:=\max_{k\in C_j}\frac{\|X_{\cdot k}\|_2}{\sqrt n}, \]
where $X_{\cdot k}$ refers to the $k$-th column of $X$.
Conditionally on any design $X$ satisfying
\[ \lambda \geq 4\left( \sum_{j=1}^d \frac{b_j^2}{2n} \log\frac{2d|C_j|}{\eta} \right)^{1/2}, \]
the event
\[ \Omega_\lambda = \left\{ P^*(\nabla\mathcal L_n(\beta^*)) \leq\frac{\lambda}{4} \right\} \]
holds with probability at least $1-\eta$.
\end{lemma}
\begin{proof}
Let
\[ \xi_i:=y_i-\sigma(X_i^\top\beta^*). \]
Then
\[ \mathbb E[\xi_i\mid X]=0, \qquad \nabla\mathcal L_n(\beta^*) = -\frac1nX^\top\xi. \]
Conditionally on $X$, $\xi_i\in[-\sigma(X_i^\top\beta^*),1-\sigma(X_i^\top\beta^*)]$, an interval of length one.
Thus $X_{ik}\xi_i/n$ lies in an interval of length $|X_{ik}|/n$.

Applying the bounded-summand inequality of \citet[Theorem~2]{Hoeffding1963} conditionally on $X$, we obtain, for a nonzero column $X_{\cdot k}$,
\[ \mathbb P\left( \left|\frac1n\sum_{i=1}^nX_{ik}\xi_i\right|>a \,\middle|\,X \right) \leq 2\exp\left( -\frac{2n^2a^2}{\|X_{\cdot k}\|_2^2} \right). \]
For $k\in C_j$, we have $\|X_{\cdot k}\|_2^2\leq nb_j^2$.
Taking
\[ a_j:= b_j\sqrt{\frac1{2n}\log\frac{2d|C_j|}{\eta}}, \]
we obtain
\[ \mathbb P\left( \left|\frac1n\sum_{i=1}^nX_{ik}\xi_i\right|>a_j \,\middle|\,X \right) \leq\frac{\eta}{d|C_j|}. \]
Zero columns contribute zero and satisfy the same conclusion directly.

A union bound over all coordinates and groups gives
\[ \mathbb P\left( \exists j:\left\|\frac1nX_{C_j}^\top\xi\right\|_\infty>a_j \,\middle|\,X \right) \leq \sum_{j=1}^d\sum_{k\in C_j}\frac{\eta}{d|C_j|} =\eta, \]
where $X_{C_j}$ denotes the columns of $X$ indexed by $C_j$.
Therefore, with conditional probability at least $1-\eta$,
\begin{align*}
P^*(\nabla\mathcal L_n(\beta^*))
&= \left( \sum_{j=1}^d \left\|\frac1nX_{C_j}^\top\xi\right\|_\infty^2 \right)^{1/2}\\
&\leq \left(\sum_{j=1}^d a_j^2\right)^{1/2}\\
&= \left( \sum_{j=1}^d \frac{b_j^2}{2n}\log\frac{2d|C_j|}{\eta} \right)^{1/2}\\
&\leq\frac{\lambda}{4}.
\end{align*}
\end{proof}

\begin{proof}[Proof of Theorem~\ref{gc:thm:logistic-bounds}]
Choose the constants and design event from
Lemma~\ref{gc:lem:logistic-lower}.
The logistic lower bound is uniform in $\mathcal E$ and $\lambda$,
so it applies at the fitted allowance and at any permitted
design-dependent regularization parameter. In
Theorem~\ref{gc:thm:general-bounds}, take
$r=\widetilde r_{\Sigma,\mathcal E}$,
$\kappa=\kappa_{\mathrm{log}}$, and the present finite $r_0$.
The two inequalities in \eqref{gc:eq:logistic-localization} are
exactly the theorem's lower-radius and localization requirements.
The quadratic polynomial $\kappa_{\mathrm{log}}x^2-Ax-\mathcal E$
is negative or zero between its nonpositive and nonnegative roots,
so its strict positivity at $r_0>0$ implies $q_{\mathcal E}<r_0$.
Together with $\widetilde r_{\Sigma,\mathcal E}<r_0$, this gives
$B_{\mathcal E}<r_0$ and proves the estimation and Bregman claims.

To identify the prediction quantity, put $\eta=X_i^\top\beta^*$,
$\hat\eta=X_i^\top\hat\beta_{t,\lambda}$, and
$b(a)=\log(1+e^a)$. The identities
$\log\sigma(a)=a-b(a)$ and
$\log\{1-\sigma(a)\}=-b(a)$ give
\begin{align*}
\operatorname{kl}(p_i^*,\hat p_i)
&=p_i^*\{\eta-b(\eta)-\hat\eta+b(\hat\eta)\}
 +(1-p_i^*)\{-b(\eta)+b(\hat\eta)\}\\
&=b(\hat\eta)-b(\eta)-p_i^*(\hat\eta-\eta).
\end{align*}
Averaging over $i$ gives exactly
$\mathcal D_n(\hat\beta_{t,\lambda},\beta^*)$.
For fixed $p\in(0,1)$,
\[
\frac{\partial}{\partial q}\operatorname{kl}(p,q)
=\frac{q-p}{q(1-q)},\qquad q(1-q)\leq\frac14.
\]
If $q\geq p$, integration from $p$ to $q$ shows
$\operatorname{kl}(p,q)\geq4\int_p^q(s-p)\,ds=2(q-p)^2$.
If $q<p$, integrate instead
$4\int_q^p(p-s)\,ds$ to obtain the same bound.
This proves \eqref{gc:eq:logistic-probability-prediction}.

Finally, conditional on $X$, the score lemma gives
$\mathbb P(\Omega_\lambda^c\mid X)\leq\eta$.
Taking expectations and using the design-event probability,
\[
\mathbb P\{(\mathcal A_{\mathrm{log}}\cap\Omega_\lambda)^c\}
\leq\mathbb P(\mathcal A_{\mathrm{log}}^c)
+\mathbb E\mathbb P(\Omega_\lambda^c\mid X)
\leq e^{-c_{\mathrm{log}}n}+\eta.
\]
On this intersection, the conclusions hold whenever
\eqref{gc:eq:logistic-localization} holds.
\end{proof}

\begin{proof}[Proof of Corollary \ref{rec:cor:logistic}]

Since the logistic loss is nonnegative, continuity and
\eqref{rec:eq:penalty-coercivity} ensure that both penalized
objectives attain their minima. Comparing with zero, for which
$\mathcal L_n(0)=\log2$, gives
\[
P_t(\hat\beta_{t,\lambda})\leq\frac{2\log2}{\lambda},
\qquad
P(\hat\beta_{\infty,\lambda})\leq\frac{2\log2}{\lambda}.
\]
Consequently, \eqref{rec:eq:penalty-coercivity} and
\eqref{gc:eq:heat-error} imply
\[
\mathcal E
\leq\frac{2(\log2)a_t}{\lambda}
       (\sqrt{C_{\max}}+1)
=\overline{\mathcal E}_t.
\]
Let $\mathcal D_X$ denote the stipulated design event.
The conditional score lemma gives
$\mathbb P(\Omega_\lambda^c\cap\mathcal D_X)\le\eta$ after
taking expectations over $X$. The local logistic curvature event
$\mathcal A_{\mathrm{log}}$ has failure at most
$e^{-c_{\mathrm{log}}n}$. Therefore
\[
 \mathbb P(\mathcal D_X\cap\Omega_\lambda\cap
                  \mathcal A_{\mathrm{log}})
 \ge1-\delta_X-\eta-e^{-c_{\mathrm{log}}n}.
\]

The explicit compatibility bound and monotonicity of the lower
radius give $A\le\bar A$ and
$\widetilde r_{\Sigma,\mathcal E}\le\bar r_t$.
Condition \eqref{rec:eq:logistic-localization} thus implies
the actual localization conditions in
\eqref{gc:eq:logistic-localization}.
Theorem~\ref{gc:thm:logistic-bounds} applies and yields
\[
 \|\hat\beta_{t,\lambda}-\beta^*\|_\infty
 \le\|\hat\beta_{t,\lambda}-\beta^*\|_2
 \le\frac{B_{\mathcal E}}{\sqrt{\rho_{\min}}}
 \le\frac{\bar B_t}{\sqrt{\rho_{\min}}}
 =\bar\delta^{\,\mathrm{log}}_t.
\]
The last inequality follows because the nonnegative quadratic root
is nondecreasing in $A$ and $\mathcal E$.
This proves \eqref{rec:eq:logistic-error-event}.
Theorem~\ref{rec:thm:support} and
Corollary~\ref{rec:cor:groups} now give all four deterministic
recovery implications on the same event.
If a separate actual-localization event is used, intersect with it,
apply Theorem~\ref{gc:thm:logistic-bounds} directly there, and use
the same upper bounds on $A,\mathcal E$ and the lower radius to obtain
the last display. A union bound loses at most
$\delta_{\mathrm{loc}}$.
\end{proof}

\end{document}